\documentclass[11pt,reqno]{amsart}
\usepackage{amsmath,amssymb,amsthm}
\usepackage[hidelinks]{hyperref}
\newtheorem{theorem}{Theorem}[section]
\newtheorem{lemma}[theorem]{Lemma}
\newtheorem{question}[theorem]{Question}
\newcommand{\N}{\mathbb N}
\newcommand{\Z}{\mathbb Z}
\newcommand{\Fr}{\operatorname{Fr}}
\newcommand{\cat}{\mathbin{{}^\frown}}
\newcommand{\Ftwo}{\mathbb F_2}
\title[Two counterexamples to hypersmoothness]{Commuting maps and commutative monoid shifts above $E_1$}
\author{Ruijun Wang}
\date{}
\begin{document}
\begin{abstract}
We show counter-examples of the equivalence relations generated by commuting maps are not hypersmooth. This gives a negative answer to a well-known question. We then continuously reduce this relation to the free part of the binary shift of commutative monoid $\mathbb N^\ell$ in each dimension $\ell\geq 3$. This disproves a conjecture of Schneider. In every dimension $d\ge2$ the binary shift is strictly below the countably infinite alphabet shift, which is strictly below the Cantor alphabet shift in the sense of Borel reducibility. The Cantor alphabet shift reduces to the binary shift in dimension $d+1$. Finally, we compare these equivalence relations with other benchmark equivalence relations above $E_1$.
\end{abstract}
\maketitle
\raggedbottom

\section{Introduction}

In \cite[Theorem~8.1]{DJK}, Dougherty, Jackson and Kechris proved that the equivalence relation generated by a single Borel function on a standard Borel space is an increasing union of countable many smooth Borel equivalence relations, aka, hypersmooth. It is a well-known question whether the same conclusion holds for pairwise commuting Borel functions. And this question attracts many groups of people. Greb\'ik and Higgins recorded this question in \cite[Question~6.2]{GH}. Dai asked a similar question in \cite[Problem 44]{Openproblems}, and it turned out to have a negative answer. In \cite{SWY}, Shinko, Weilacher and Yu proved that the equivalence relation generated by countable many bounded-to-one commuting families is hyperfinite, and asked a further question about Borel asymptotic dimension. In \cite{WYZ}, J. Wang, Yu and Zhu answered the Borel asympotitic dimension question, it extends previous results. In \cite{GHZ}, Gao, Hu and Zou also studied this equivalence relation and the Borel edge chromatic number of the graph.

In \cite{Sch}, Schneider studied the $\mathbb N^\ell$ shift actions on binary alphabet $2^{\mathbb N^\ell}$. His Conjecture~1.1 asserts hypersmoothness for the full binary shift in every dimension. His Corollary~5.10 and Theorem~6.24 give the $\ell=2$ case. Conjecture~1.2 states the commuting-map assertion of Greb\'ik and Higgins. For a countably infinite alphabet, Schneider singled out a planar system whose configurations have distinct labels, increasing in antidiagonal order \cite[Example~7.13]{Sch}. Our first result answers his question about that system.

\begin{theorem}\label{thm:pair}
Let $s$ run through the increasing enumerations of infinite subsets of $\N$, and put
\[
 x_s(i,j)=s\!\left(\binom{i+j+1}{2}+j\right),\qquad i,j\in\N.
\]
The two coordinate shifts on the space of arrays $x_s$ are commuting continuous selfmaps. Their generated equivalence relation is not hypersmooth. Each map has a fiber of cardinality $2^{\aleph_0}$.
\end{theorem}

The example answers Question~6.2 with two generators. Its antidiagonals exhibit two distinct kinds of common future. Changing a finite prefix without changing its length gives displacement zero. Sliding the word on every antidiagonal by one letter gives displacement $e_2-e_1$. A smooth exhaustion would distinguish these displacements modulo two at all sufficiently late stages. We use the Galvin--Prikry theorem to choose one pair of arrays for which infinitely many stages identify their parity bits, although every antidiagonal has been slid by one letter.


\begin{theorem}\label{thm:binary}
For every $\ell\geq 3$, the common-future equivalence relation of the shift action of $\N^\ell$ on $2^{\N^\ell}$ is not hypersmooth, already on the set of configurations with pairwise distinct forward translates.
\end{theorem}

Thus the binary shift is hypersmooth exactly in dimensions one and two. Schneider gave reductions between full shifts in different dimensions \cite[Lemmas~10.9--10.10]{Sch}. We give a direct binary code for which freeness can be checked from the positions of the last ones in its columns.

However, the following question is still open.

\begin{question}
    Is the common-future relation generated by countably many countable-to-one pairwise commuting functions hyperfinite?
\end{question}

We next compare the shifts as both the alphabet and
the dimension vary in the sense of Borel reducibility. Write $S_d(A)$ for the common-future relation on
$A^{\N^d}$, and abbreviate
\[
       B_d=S_d(2),\qquad I_d=S_d(\N),\qquad C_d=S_d(2^\N).
\]
Here $E<_B F$ means that $E$ Borel reduces to $F$ and $F$ does not
Borel reduce to $E$. Write $\sim_B$ for mutual Borel reducibility.

\begin{theorem}\label{main:hierarchy}
For every $d\ge2$,
\[
              B_d<_B I_d<_B C_d\le_B B_{d+1}.
\]
In particular the binary shifts in successive dimensions have distinct
degrees, and $I_d<_B B_{d+1}$. Moreover, every Borel homomorphism from
$C_d$ to $I_d$ sends a continuously embedded copy of $E_1$ to arrays
which all agree on one common translated orthant.
\end{theorem}

The upper bound $C_d\le_B B_{d+1}$ is due to Schneider. For the first
strict inequality we use $d-1$ independently sliding families of
increasing words. Their displacements constrain the possible images
of a Borel reduction. For the second, we attach a real to each letter
and vary those reals on progressively later antidiagonals. Here $E_1$
is eventual equality of sequences of reals. The two separation arguments
appear in Theorems~\ref{cmp:finite} and~\ref{alph:collapse}.

There is a geometric description of the remaining comparison.
For $h\in\Z^D$ let $h^+,h^-$ be its positive and negative parts.
A set of sites is cofinal if it meets every translated orthant.
Let $R_D$ be the restriction of $B_D$ to the free arrays $x$ with
the following property. For every rational linear hyperplane $H$
containing a strictly positive vector and every $0\ne h\in H\cap\Z^D$,
there is an affine translate of $H$ containing cofinally many $u$
with $x(u+h^+)\ne x(u+h^-)$. The symbol $\sqcup$ denotes a disjoint
sum of equivalence relations.

\begin{theorem}\label{main:residual}
For $d\ge2$ and $D=d+1$,
\[
       B_D\sim_B C_d\sqcup R_D,\qquad
       I_d\not\le_B R_D,\qquad B_d\times E_1\le_B R_D<_B B_D .
\]
Also $C_d\times E_1\le_B B_D$. In dimension two one has
$C_2\times E_1\sim_B C_2$.
\end{theorem}

In particular, $B_{d+1}\le_B C_d$ holds exactly when
$R_{d+1}\le_B C_d$, since a constant tag distinguishes two disjoint
copies of $C_d$. In the other direction $C_d\not\le_B R_{d+1}$ follows
from $I_d\le_B C_d$. Thus $C_d<_B B_{d+1}$ is equivalent to the
incomparability of $C_d$ and $R_{d+1}$. Whether this strict inequality
holds remains open here. The disjoint-sum description is
Lemma~\ref{lem:residual-sum}. The omitted degree $I_d$ is identified
in Theorem~\ref{cmp:residual-nonreduction}. The product bounds and
the planar equality are Theorems~\ref{low:product}, \ref{low:resproduct}
and~\ref{thm:planar-absorption}. Strictness of $R_D<_B B_D$ follows
from $I_d\le_B B_D$ and $I_d\not\le_B R_D$.

\begin{theorem}\label{main:bench}
Let $R$ be the relation of Theorem~\ref{thm:pair}, one of $I_d,C_d$
for $d\ge2$, or $B_d$ for $d\ge3$. Then $E_1<_B R$, and $R$ is
Borel incomparable with both $E_3=E_0^\N$ and $E_1^\N$.
These comparisons also hold on the free parts of those full shifts.
Every common-future relation of $d\ge2$ commuting Borel maps is
strictly below the Bernoulli jump $E_1^{[\Z^{d-1}]}$, the
Friedman--Stanley jump $E_1^+$, and bounded difference on
$\mathbb R^\N$. For the binary shift in dimension three the sharper
bound $B_3<_B E_1^{[\Z]}$ holds.
\end{theorem}

Section~\ref{alph:benchmarks} proves the benchmark comparisons.
The last assertion uses a hypersmooth subrelation of $R_3$ whose
displacements lie in the plane $a_1=a_2$. The induced planar action admits
countably many binary observations which together detect each nonzero
displacement. Section~\ref{sec:planar-observations} proves the criterion
used for this plane and for $C_2\times E_1$.

This paper is a collaboration with artificial intelligence. The author had some partial results when using gpt 5.6 and gpt 6, then finishes the paper by gpt 6.2. The AI proves the main theorem under human suggestions and writes early drafts. The author revises the paper and improves readability. The author has reviewed all AI-generated content.

\section{Preliminaries}

We use $\N=\{0,1,2,\ldots\}$, give countable alphabets the discrete topology, and use the product topology on array spaces. A Borel equivalence relation $E$ on a standard Borel space $X$ is \emph{smooth} if there is a Borel map $q:X\to 2^\N$ with $xEy$ exactly when $q(x)=q(y)$. It is \emph{hypersmooth} if $E=\bigcup_n F_n$ for an increasing sequence of smooth Borel equivalence relations. A Borel map $f:X\to Y$ \emph{reduces} $E$ to $D$ if $xEy$ exactly when $f(x)D f(y)$. Hypersmoothness pulls back along reductions, since one may pull back the levels of an exhaustion and compose their classifiers with $f$.

For commuting selfmaps $T_1,\ldots,T_d$ write $T^a=T_1^{a_1}\cdots T_d^{a_d}$. The equivalence relation they generate is the \emph{common-future relation}
\begin{equation}\label{eq:common}
 x E_T y \quad\Longleftrightarrow\quad (\exists a,b\in\N^d)\ T^a x=T^b y .
\end{equation}
Indeed, the right-hand side contains every generating edge. Transitivity follows by applying $T^c$ to a witness $T^a x=T^b y$ and $T^b$ to a witness $T^c y=T^e z$. Each witnessed pair also lies in the generated relation. For Borel maps \eqref{eq:common} is Borel. For the shifts on $A^{\N^d}$, given by $(T^a x)(v)=x(v+a)$, we denote it by $E_d^A$. We write $\Fr(A^{\N^d})$ for the Borel set of points $x$ at which $a\mapsto T^a x$ is injective.

On the free part the \emph{displacement} of $x E_T y$ is
\[
 \Delta(x,y)=a-b \quad\text{when }T^a x=T^b y.
\]
A second witness $(a',b')$ yields $T^{a+b'}x=T^{a'+b}x$, so freeness gives $a-b=a'-b'$. Choosing the first witness in an enumeration gives Borel measurability. Composing witnesses as in \eqref{eq:common} gives additivity. For the planar counterexample we use only one coordinate of $\Delta$, reduced modulo two.

We use $S_d(A)$ interchangeably with $E_d^A$, and take a real to be an
element of $2^\N$ when coding standard Borel spaces. A homomorphism
of equivalence relations is a map preserving related pairs. A continuous
embedding is an injective reduction that is a homeomorphism onto its
image. Products and countable powers of relations compare the
corresponding coordinates independently. An invariant set is a union
of equivalence classes.

\subsection*{Benchmark relations}
Write $E_0$ for eventual equality on $2^\N$ and $E_1$ for eventual
equality on $(2^\N)^\N$. In the latter, $x\,E_1\,y$ if
$x_n=y_n$ as reals for every sufficiently large $n$. Put $E_3=E_0^\N$.
A hypersmooth Borel relation reduces to $E_1$ by taking the sequence
of classifiers for its increasing smooth levels.
Conversely eventual equality is the increasing union of the kernels
of the maps deleting an initial segment.

For a relation $F$ on $X$, the Friedman--Stanley jump $F^+$ identifies
two sequences in $X^\N$ if they enumerate the same set of $F$-classes.
For a countable abelian group $\Gamma$, the Bernoulli jump
$F^{[\Gamma]}$ on $X^\Gamma$ identifies $x,y$ if some $c\in\Gamma$
satisfies $x(g+c)\,F\,y(g)$ for every $g\in\Gamma$ \cite{CC}.
Bounded difference, denoted $\ell_\infty$, relates $x,y\in\mathbb R^\N$
when $\sup_n|x_n-y_n|<\infty$.

\subsection*{Parity on smooth approximations}
A Borel $\Ftwo$-valued cocycle on $E$ is a Borel function $c(x,y)$ on related pairs with $c(x,z)=c(x,y)+c(y,z)$ whenever $xEyEz$.

\begin{lemma}\label{lem:parity}
If $E$ is hypersmooth and $c:E\to\Ftwo$ is a Borel cocycle, there is a Borel map $h:X\to 2^\N$ such that for every $xEy$,
\[
 h(x)(k)-h(y)(k)=c(x,y)\quad\text{in }\Ftwo
 \qquad\text{for all sufficiently large }k.
\]
\end{lemma}

\begin{proof}
Fix a smooth level $F$ of an exhaustion of $E$. On $X\times\Ftwo$ put
\[
 (x,i)R(y,j)\quad\Longleftrightarrow\quad xFy\ \text{and}\ i-j=c(x,y).
\]
Inside each set $[x]_F\times\Ftwo$ there are exactly two $R$-classes, since every $(y,j)$ in this set is $R$-equivalent to exactly one of $(x,0),(x,1)$.

We verify that $R$ is smooth. Otherwise the Harrington--Kechris--Louveau dichotomy \cite{HKL} gives a Borel reduction of eventual equality $E_0$ on $2^\N$ to $R$. Composing this map with the projection to $X$ and a classifier for $F$ gives a Borel $E_0$-invariant map into $2^\N$. Such a map is constant on a comeager set. Indeed, the inverse image of each coordinate test is invariant under all finite bit flips and has the Baire property. If it is nonmeager, it is comeager on a cylinder, whose translates by finite bit flips cover $2^\N$. It is then comeager everywhere. Taking all coordinate tests proves the claim. The putative reduction therefore maps a comeager set into at most two $R$-classes. Its preimage there would be contained in at most two $E_0$-classes, each countable. This is impossible.

Order binary sequences lexicographically and fix a Borel classifier $q$ of $R$. Let $h_F(x)$ be the bit $i$ for which $q(x,i)$ is smaller than $q(x,1-i)$. These values differ. If $xFy$, the ordering matches $(x,i)$ with $(y,i-c(x,y))$. Thus $h_F(x)-h_F(y)=c(x,y)$. Taking these bits at successive levels of the exhaustion gives $h$.
\end{proof}

\subsection*{Reading Borel functions on infinite subsets}
For an infinite $L\subseteq\N$, we identify $[L]^\omega$ with the increasing enumerations of its infinite subsets. Its topology has a basis of cylinders fixing an initial segment. Write $A\cat w$ for concatenation when the finite increasing word $A$ lies below the infinite increasing sequence $w$.

\begin{lemma}\label{lem:reading}
For any countable family of Borel bit-valued functions on $[L]^\omega$, there is an infinite $M\subseteq L$ on which each function is continuous on all of $[M]^\omega$. One may include countably many Borel functions with values in the discrete space $\N$.
\end{lemma}

\begin{proof}
List the bit tests as $f_0,f_1,\ldots$. Suppose $m_0<\cdots<m_{k-1}$ have been selected and an infinite reservoir above them has been retained. For each subset $a$ of the selected points in increasing order, apply the Galvin--Prikry theorem \cite{GP} to the Borel coloring $w\mapsto f_k(a\cat w)$ on infinite subsets of the reservoir. Successive thinnings for the finitely many $a$ give an infinite set on which each of these colorings is constant. Choose its least element for $m_k$ and retain its remaining tail. For $M=\{m_k:k\in\N\}$, the value of $f_k$ on $[M]^\omega$ depends only on which of $m_0,\ldots,m_{k-1}$ occur. This is a continuous test. For a natural-valued function include the bit tests of equality to each possible value.
\end{proof}

\subsection*{Products of overlap graphs}
If $I$ is a finite linearly ordered alphabet, identify $[I]^r$ with its strictly increasing words of length $r\geq 1$. Give these words a directed edge $u\to v$ when some increasing word of length $r+1$ has $u$ as its initial $r$ letters and $v$ as its final $r$ letters. A directed edge of a product is a directed edge in every coordinate, with the same orientation.

\begin{lemma}\label{lem:products}
For each sequence $r_1,r_2,\ldots$ of positive integers and each infinite $M\subseteq\N$, there exist finite subsets $I_1<I_2<\cdots$ of $M$ such that every two-coloring of $\prod_{j=1}^m[I_j]^{r_j}$ has a monochromatic directed edge, for every $m\geq1$. Here $I<J$ means $\max I<\min J$.
\end{lemma}

\begin{proof}
A closed walk of odd length in the underlying undirected graph suffices. Record a walk by a word of signs, with $+$ for traversing an edge in its direction and $-$ for traversing it backwards. At each stage we construct closed walks with the same sign word in all the factors constructed so far. Synchronizing the walks then gives a closed walk in their product.

Begin with the one-letter word $\tau=+$ and no factors. Inductively let the common sign word $\tau$ have odd length and positive signed sum $d$ (in the construction $d=1$). For a new factor of word length $r$, take $b$ so that $bd\geq d+r$. Replace $\tau$ by
\[
 \sigma=\tau^b(\tau^{-1})^{b-1},
\]
where $\tau^{-1}$ reverses the order and flips every sign. In all earlier factors we may follow their old walk $b$ times and reverse it $b-1$ times. The new word still has odd length and signed sum $d$.

For the new factor let $p$ be the running signed sum, beginning at $0$. During $\tau^b$ use as vertex the length-$r$ window beginning at position $p$ in the integer sequence $L_+(z)=z$, $z\in\Z$. During the remaining steps use the corresponding window in the strictly increasing sequence
\[
 L_-(z)=
 \begin{cases}
 z-d,&z<d+r,\\
 z,&z\geq d+r .
 \end{cases}
\]
At the switch $p=bd$ the two windows coincide. The last window, at $p=d$, is $0,1,\ldots,r-1$, the initial window. A unit change of $p$ traverses an overlap edge with the prescribed sign. Embed the finitely many integer letters used into a finite subset of $M$ above the earlier alphabets, preserving order. This supplies the new factor and extends the induction.
\end{proof}

\section{The planar counterexample}

\begin{proof}[Proof of Theorem~\ref{thm:pair}]
Work on $X=[\N]^\omega$ with the topology of increasing enumerations. Put $t_n=n(n+1)/2$ and let
\[
 W_n(s)=\big(s(t_n),s(t_n+1),\ldots,s(t_{n+1}-1)\big).
\]
The word $W_n(s)$ lists the $n$th antidiagonal of $x_s$ in order of increasing second coordinate. The map $s\mapsto x_s$ is a homeomorphism onto its range, since it merely reindexes coordinates. The two coordinate shifts induce maps $U_1,U_2$ on $X$ by $x_{U_i s}(v)=x_s(v+e_i)$. In $U_1s$ the $n$th word is the initial $n+1$ letters of $W_{n+1}(s)$, while in $U_2s$ it is the final $n+1$ letters of that same word. Reading the new words in sequence gives an increasing enumeration in either case. The two maps are continuous and commute. Distinct sites in $x_s$ carry distinct labels, so evaluation at $(0,0)$ distinguishes all forward translates of $x_s$.

For the fiber assertion take $s(k)=4(k+1)$. The map $U_1$ discards the last letter of each $W_n(s)$ for $n\geq1$. Add $0$ or $1$ to each discarded letter independently. The result is still strictly increasing, and all resulting inputs have the same $U_1$-image. Varying the first letters instead gives the assertion for $U_2$. In both cases this gives continuum many inputs, the cardinality of $X$.

Let $E$ be the common-future relation and suppose it is hypersmooth. Apply Lemma~\ref{lem:parity} to $c(s,t)=\Delta(s,t)_2\bmod 2$, and fix the resulting $h$. Two kinds of common futures determine the behavior of its bits.
\begin{enumerate}
\item\label{it:zero} For finite increasing words $A,B$ of the same length and an infinite tail $w$ above them, $h(A\cat w)$ and $h(B\cat w)$ agree eventually. Indeed the two arrays differ at only finitely many sites. Shifting both by the same sufficiently large vector removes all differences, giving displacement zero.
\item\label{it:odd} If $W_n(s)\to W_n(t)$ for each $n\geq1$, then $h(s)$ and $h(t)$ differ eventually at every coordinate. Indeed the final $n$ letters of $W_n(s)$ equal the initial $n$ letters of $W_n(t)$. Thus $U_2s=U_1t$ and the second coordinate of the displacement $e_2-e_1$ is one.
\end{enumerate}

We construct an infinite pair satisfying the shell overlaps of \eqref{it:odd} while forcing agreement of the output bits at infinitely many fresh indices. At a finite stage let $A,B$ be the two prefixes already chosen, of the same length and ending at the boundary between two antidiagonals. All their corresponding complete words are joined by a directed edge. Keep an infinite reservoir $L$ above both prefixes. Start with empty prefixes and $L=\N$.

By \eqref{it:zero} the following function on $[L]^\omega$ takes finite values:
\[
 N(w)=\min\{a:\ h(A\cat w)(k)=h(B\cat w)(k)\text{ for every }k\geq a\}.
\]
It is Borel by its countable defining tests. Lemma~\ref{lem:reading} gives an infinite $M\subseteq L$ such that $N$ and every output bit of $h(A\cat w)$ and $h(B\cat w)$ are continuous on $[M]^\omega$.

Take the successive lengths of the remaining antidiagonals for $r_1,r_2,\ldots$ in Lemma~\ref{lem:products}, obtaining $I_1<I_2<\cdots$ in $M$. Concatenation embeds the product $\prod_{j\geq1}[I_j]^{r_j}$ continuously into $[M]^\omega$. Its image $C$ is nonempty and compact, so $N$ is bounded on $C$. Choose $k$ above this bound and above all indices selected at earlier stages. The $k$th bits for $A\cat w$ and $B\cat w$ agree throughout $C$.

For each $w\in C$, choose a prefix cylinder in the full space $[M]^\omega$ containing $w$ on which both $k$th bits are constant. Finitely many of these cylinders cover $C$. Choose $m\geq1$ so that $r_1+\cdots+r_m$ is at least the length of every defining prefix in this cover. Each vertex $u$ of $\prod_{j=1}^m[I_j]^{r_j}$, read as a single prefix, extends to a point of $C$. A covering cylinder containing this point is determined by an initial segment of $u$. Hence every continuation of $u$ in $[M]^\omega$ gives the same common bit, even if the continuation lies outside $C$. Denote this bit by $\chi(u)$.

By Lemma~\ref{lem:products} there is a directed edge $u\to v$ with $\chi(u)=\chi(v)$. Append $u$ to $A$ and $v$ to $B$, and retain as reservoir the elements of $M$ above $\max I_m$. Each newly appended pair of antidiagonal words has the required overlap. For any later continuations of the two enlarged prefixes, the $k$th bit on the first side is $\chi(u)$ and that on the second side is $\chi(v)$.

Iterate these choices. Each stage commits at least one more complete antidiagonal, so the unions of the prefixes are increasing sequences $s,t$ with $W_n(s)\to W_n(t)$ for every $n\geq1$. At all the chosen indices $k$ we have $h(s)(k)=h(t)(k)$. Those indices are strictly increasing, contradicting \eqref{it:odd}.
\end{proof}

\section{The binary counterexamples}

\begin{proof}[Proof of Theorem~\ref{thm:binary}]
Fix $m\geq2$. We first encode any $x\in\N^{\N^m}$ as a binary array $Z_x$ on $\N^{m+1}$. Write the source coordinates as $(i,q)\in\N\times\N^{m-1}$. For $p,t\in\N$ put
\[
 Z_x(p,q,t)=
 \begin{cases}
  0,&t>p,\\
  1,&t=p,\\
  \mathbf 1_{\{x(t,q)=p-t-1\}},&t<p .
 \end{cases}
\]
This map is continuous. Write $T$ for the source shifts and $S$ for the target shifts. The differences $p-t$ are preserved by translating $p,t$ equally, whence
\[
 Z_{T^{(a,v)}x}=S^{(a,v,a)}Z_x .
\]
Thus the code preserves common futures.

Conversely suppose $S^{(\alpha,\beta,\gamma)}Z_x=S^{(\alpha',\beta',\gamma')}Z_y$. At a fixed $q$ and sufficiently large $p$, the last $1$ in the $t$-column on the left occurs at $p+\alpha-\gamma$. On the right it occurs at $p+\alpha'-\gamma'$. Thus
\[
 k=\alpha-\gamma=\alpha'-\gamma'.
\]
For $t\geq t_0=\max(0,k)$ and $j\in\N$, evaluate the array equality at $p=t+j+1-k$. This puts both entries below their respective last ones. We obtain, for all $q$,
\[
 \mathbf 1_{\{x(t+\gamma,q+\beta)=j\}}
 =
 \mathbf 1_{\{y(t+\gamma',q+\beta')=j\}} .
\]
As $j$ varies, this identifies the labels. Consequently
$T^{(t_0+\gamma,\beta)}x=T^{(t_0+\gamma',\beta')}y$.
This proves reflection of common futures. If $x=y$ is free, the last equality forces $\gamma=\gamma'$ and $\beta=\beta'$, and the marker identity gives $\alpha=\alpha'$. Hence $Z_x$ is free.

For $\ell=3$, take $m=2$ and compose $s\mapsto x_s$ from Theorem~\ref{thm:pair} with $x\mapsto Z_x$. For $\ell>3$ take $m=\ell-1$ and fix an injection $\iota:\N\times\N^{\ell-3}\to\N$. Use the source arrays
\[
 x_s^\sharp(i,j,w)=\iota\big(x_s(i,j),w\big).
\]
A common future of $x_s,x_{s'}$ extends to one of $x_s^\sharp,x_{s'}^\sharp$ by using zero shifts in the new coordinates. Conversely, equality of two forward translates of the tagged arrays forces the two translations in $w$ to coincide and gives equality of the corresponding translates of $x_s,x_{s'}$. In particular all $x_s^\sharp$ are free. Thus in every dimension $\ell\geq3$ we have a continuous reduction of the relation of Theorem~\ref{thm:pair} to $E_\ell^2$ on $\Fr(2^{\N^\ell})$. Hypersmoothness there would pull back to the planar counterexample. The same conclusion holds for the full binary shift, since an exhaustion restricts to any Borel subset.
\end{proof}

\section{Independent slides in triangular arrays}\label{cmp:slides}
Write $X=[\N]^\omega$ and arrange each increasing enumeration in shells
of lengths $s_n=n+1$ as in Theorem~\ref{thm:pair}. In coordinates
$(n-q,q)$, $0\le q\le n$, the shell is read in increasing order of $q$.
Let $U_1,U_2$ be the two shifts on $X$. The new shell $n$ is obtained
from the old shell $n+1$ by deleting its last or first entry, respectively.
On $X^k$, $k\ge1$, let $V_0$ apply $U_1$ in every component, and let
$V_j$ apply $U_2$ in component $j$ and $U_1$ elsewhere, $1\le j\le k$.
These maps commute. Define $A_k$ by
\[
 x\,A_k\,y\quad\Longleftrightarrow\quad
 V^a x=V^b y\text{ for some }a,b\in\N^{k+1}
                  \text{ with }|a|_1=|b|_1 .
\]
Padding witnesses proves transitivity.

\begin{lemma}\label{cmp:tester}
$A_k\le_B I_{k+1}$ by a continuous reduction. A positive slide in
component $j$, replacing its word in every shell by the next overlapping
window and fixing all other components, is an $A_k$-pair.
\end{lemma}
\begin{proof}
At site $a=(a_0,\ldots,a_k)$ code the natural number tuple
\[
       \bigl(|a|_1,(x_j(|a|_1-a_j,a_j))_{1\le j\le k}\bigr).
\]
The second part is an equivariant forward name, since $V^a$ acts on
component $j$ by $U_1^{|a|_1-a_j}U_2^{a_j}$. It is injective, since
$a_0=i,a_j=q$ and all other entries zero recover $x_j(i,q)$.
Thus equality of cropped names gives equality of the corresponding
forward images, and the first entry enforces equal grades. Conversely
equal-grade witnesses give equality of the cropped names. For a slide
$x\to y$ one has $V_jx=V_0y$.
\end{proof}

\subsection{Stabilizing the displacements}
Write $\|\cdot\|$ for the sup norm and interpret vector inequalities
coordinatewise. For a word in the signs $+,-$, its inverse is read
backwards with the signs reversed. Define
\[
 \theta_{p,p}=+,\qquad
 \theta_{p,n+1}=\theta_{p,n}^{\,m_n}(\theta_{p,n}^{-1})^{m_n-1},
 \qquad m_n=s_n+2\quad(n\ge p).
\]
The net sum is one. All partial sums of $\theta_{p,n}$ lie in
$[0,P_n]$, where $P_n=1+\sum_{h<n}(m_h-1)$. Indeed, each inverse
copy retraces the preceding path. Put $L_n=|\theta_{0,n}|$ and
$J_n=2nL_n$.

In each shell $h<N$ there is a closed walk of signs $\theta_{0,N}$
through its increasing $s_h$-words. This is the construction of
Lemma~\ref{lem:products} with the indicated $m_h$. To add shell $h$,
read the window of length $s_h$ at the current partial sum, using
the labeling $t\mapsto t$ until the first $m_h$ copies finish.
For the remaining copies use $t\mapsto t-1$ for $t<s_h+1$ and
$t\mapsto t$ otherwise. The windows agree at the changeover $m_h$,
and the last window at $1$ is the first window at $0$. Later stages
replay this closed walk and its reverse. Thus at most $P_{h+1}+s_h+2$
consecutive ranks suffice, independently of $N$.

For a target alphabet $A$ and $f:X^k\to A^{\N^D}$ write $T^a$
for the target shift by $a$. A witness $T^a f(x)=T^b f(y)$ identifies
the symbol at $v$ with that at $v+b-a$ whenever $v\ge a$.

\begin{lemma}\label{cmp:stabilize}
Let $f$ be a Borel homomorphism from $A_k$ to $S_D(A)$, with $A$
standard Borel. Prescribe finite alphabet sizes $2b_n+1$ for shell
$n$, large enough for the closed walks above, and finite radii $Q_n$.
There are successive alphabets $I_{j,n}\subseteq\N$ of those sizes,
ordered first by shell and then by component, and a common head of
$N\ge1$ shells with the following properties.
\begin{enumerate}
\item On the compact product $\mathcal K=\prod_{n,j}[I_{j,n}]^{s_n}$
every bit of every output symbol, in a fixed Borel injection
$A\hookrightarrow 2^\N$, is continuous. If $A$ is finite, agreement
through shells $n<l$ already determines $f$ on $[0,Q_l]^D$.
\item Delete $L_N$ ranks at each end of each tail alphabet ($n\ge N$).
For every simultaneous positive slide of the tail words of component
$j$ inside these remaining alphabets, keeping the head and all other
components fixed, there is one pair $a_j,b_j'\in[0,J_N]^D$ of crop
witnesses, independent of both endpoints. Thus the fixed movement
$t_j=b_j'-a_j$ works in the forward direction, and $-t_j$ in reverse,
from any site all of whose coordinates are at least $J_N$.
\end{enumerate}
\end{lemma}
\begin{proof}
Read one infinite increasing sequence in successive blocks of lengths
$s_n$ for each component in shell $n$, and concatenate the chosen words
separately in each component. This continuously parametrizes the
inputs used below. There is also a parametrization of elementary slide
pairs for each $j$. Use blocks of length $s_n+1$ in component $j$,
taking their initial and final $s_n$-windows for the two endpoints.
Use common $s_n$-words in every other component. By
Lemma~\ref{cmp:tester} these endpoints are related, so the first crop
pair in a fixed enumeration witnessing equality of their output
translates is a discrete Borel function of the parameter. Apply
Lemma~\ref{lem:reading} to all $k$ crop-pair functions and to the
single-site bit functions in the original input parametrization.

Place the alphabets in the resulting infinite set. When $A$ is
finite, before placing shell $l$, each legal head $h$ from the
previously placed shells gives a finite Borel coloring of the
remaining infinite sequences $v$, by the $f$-pattern on $[0,Q_l]^D$
of the input parametrized by $h\cat v$. Thin the reservoir by
Galvin--Prikry for each of the finitely many heads, then place shell
$l$ and continue. Every extension in $\mathcal K$ retains the
prescribed pattern. In each slide-pair parametrization the product of
the finite word spaces, with the extra letter in component $j$, is
compact. The continuous crop-pair functions there have finite range
and are determined by finitely many shells. Choose $N\ge1$ bounding
every crop coordinate and large enough that shells $n<N$ determine
all these functions.

Choose the head words at the base points of the closed walks
$\theta_{0,N}$. Realize any proposed tail slide in component $j$ by
this word of elementary slides on \emph{all} shells of component $j$.
Use the closed walks on the head. In each tail shell, extend the joint
$(s_n+1)$-word using the reserved ranks, and follow successive windows
at the partial sums of $\theta_{0,N}$. Its net sum is one and its
length $L_N$, so the padding suffices. The joint head, including the
extra letter on each oriented edge, is prescribed at each step.
Thus its elementary crop pair is independent of the tails. Reverse
the pair on a backwards edge. Crop witnesses compose by adding their
respective entries, since the shifts commute. The resulting pair is
bounded by $NL_N\le J_N$, as asserted.
\end{proof}

\subsection{Paths with a prescribed displacement}
For any integral $D\times k$ matrix $T$ let $t_j$ denote its columns.
The notation $T$ for a matrix in a product such as $Tc$ is distinct
from the shift notation $T^a$. We use the following choices of
integer coefficients.

\begin{lemma}\label{cmp:geometry}
If $T$ has deficient column rank, or if $T\mathbb R^k$ contains a
nonzero nonnegative vector, there is $c\in\Z^k\setminus\{0\}$ with
$Tc\ge0$. If $T$ has full column rank, its real image contains no nonzero nonnegative vector, and $W:\mathbb R^r\to\mathbb R^D$ is an
injective nonnegative integral matrix with $T\mathbb R^k\subseteq
W\mathbb R^r$ and $r=k+1$, then for each $i\le r$ there are integral
$c,w$ such that
\[
      Tc=Ww,\qquad c_1\ne0,\qquad w_i<0,\qquad
                 w_h>0\quad(h\ne i).
\]
\end{lemma}
\begin{proof}
A deficient rational matrix has a nonzero integer kernel vector.
In the second case the nonzero rational polyhedral intersection
contains a rational ray, and a rational preimage can be scaled to
an integral one. For the last assertion $(W^{-1}T)\mathbb R^k$ is a
hyperplane in $\mathbb R^r$ containing no nonzero nonnegative
vector. Its normal has all coordinates strictly of one sign, since
a zero entry or two entries of opposite signs would give a nonzero
nonnegative vector in the hyperplane. Its intersection with the
stated sign conditions is consequently nonempty and relatively open.
Its preimage in $\mathbb R^k$ contains a rational point off $c_1=0$.
Clear denominators in $c$ and in $W^{-1}Tc$.
\end{proof}

We explain how the bounds can be fixed before Lemma~\ref{cmp:stabilize}
selects $N$. For each $n\ge1$ there are finitely many lists of columns
with $\max_j\|t_j\|\le J_n$. For each such list choose finitely many
of the pairs $c,w$ needed in the application, with $Tc=Ww$, where
$W$ may be the identity. All the matrices $W$ used for a given list
will also be chosen in advance. Take nondecreasing integers $K_n$
bounding $1,J_n,\|c\|_1,\|w\|$ and $J_n\|c\|_1$ in every such
choice through $n$, and put $K_0=1$. Use alphabets of ranks
$0,\ldots,2b_n$, with
\[
        b_n=20(P_{n+1}+s_n+2)(K_n+1)+10(L_n+1).
\]
Larger center ranks and alphabets work as well. Choose strictly
increasing $H_n>(P_{n+1}+4)K_n$. For finite alphabets take
\[
 Q_n=n+H_n\max\bigl(\{1\}\cup
        \{\|W\|_{\infty\to\infty}:W\text{ chosen through }n\}\bigr).
\]
Here the matrix norm is the maximum row sum. Apply
Lemma~\ref{cmp:stabilize} with these sizes and radii. Below, $T$ is
the resulting matrix with columns $t_j$ and $N$ its cutoff.

Fix a component $j_*$. We use two choices of a pair $x,y$ with the
fixed head from Lemma~\ref{cmp:stabilize}. In every remaining shell
let $F(t)=b_n+4t$ and let the $x$-word in each component consist of
the ranks $F(0),\ldots,F(s_n-1)$. For $y$ change only component
$j_*$. In the first choice increase its middle rank, at
$\lfloor(s_n-1)/2\rfloor$, by one. In the second choice use the slid
word $F(1),\ldots,F(s_n)$ there.

In the first case $x$ and $y$ are $A_k$-inequivalent. Under a
witness of grade $h$ a shell of original length $s$ retains positions
$b_{j_*},\ldots,b_{j_*}+s-h-1$ on the $y$-side, where $b$ is its
witness exponent. This interval contains the altered middle letter
for all large $s$. Its rank is $1\bmod 4$ relative to $b_n$,
whereas every rank of $x$ in the same original shell is
$0\bmod4$ relative to $b_n$. Equal grades ensure that the original
shell is the same. In the second case $x\to y$ is one positive tail
slide, with target movement $t_{j_*}$.

\begin{lemma}\label{cmp:corridors}
Let $c$ be one of the prescribed integer vectors with $c_{j_*}\ne0$,
and let $l\ge N$. For either pair $x,y$ there are paths from the two
points, with the same schedule of signed tail slides, whose endpoints
agree on the first $l$ shells. The schedule substitutes the ordered
component steps of $c$ for each $+$ in $\theta_{N,l}$ and their
inverse for each $-$. At the boundaries of these substitutions an
output site initially at $v$ is at $v+pTc$, where $0\le p\le P_l$
is the current signed sum. Between boundaries its distance from the
starting boundary site is at most $J_N\|c\|_1\le K_N$. It finishes
at $v+Tc$. The transport identifies the original and final symbols
whenever every intermediate site has all coordinates at least $J_N$.
\end{lemma}
\begin{proof}
The word substituted for $+$ performs $|c_j|$ unit steps with sign
$\operatorname{sgn}(c_j)$ in components $j=1,\ldots,k$ successively.
At a boundary the local starting position of a window in component
$j$ is $c_jp$. A step in another component leaves that window fixed.
Once the paths have been constructed inside the tail alphabets,
the assertions about sites follow from Lemma~\ref{cmp:stabilize}.

On unprocessed shells read windows of length $s=s_n$ in the
increasing labeling $F$ for $x$. For $y$ use $F$ except in
component $j_*$. In the middle-letter case use
$G(t)=F(t)+\mathbf1_{\{t=\lfloor(s-1)/2\rfloor\}}$. In the slide
case use
\[
 G(t)=
 \begin{cases}
 F(t+1),&0\le t<s,\\
 F(s)+1,&t=s,\\
 F(t),&t<0\text{ or }t>s .
 \end{cases}
\]
Both labelings are strictly increasing and agree with $F$ outside
$[0,s]$. At $l=N$ these readings give the required paths since the
fixed head already agrees. Inductively require the endpoints on
processed shells $n<l$ to equal the starting words of $x$ there.
To go from $l=n$ to $n+1$, take $m=m_n$ copies of the old schedule
followed by $m-1$ inverse copies. On previously processed shells the
first copy carries either initial word to the $x$-word. Then use the
$x$-path, a loop there, and its reversals for all remaining copies.

On the newly processed shell let $e=c_j$. If $e=0$ its word remains
fixed and is common to both paths. For $e\ne0$ use the initial
labeling until the turnaround at $me$. On the way back both paths use the labeling
\[
\begin{array}{ll}
 e>0:& F'(t)=F(t-e)\ (t<me),\qquad F'(t)=F(t)\ (t\ge me),\\
 e<0:& F'(t)=F(t)\ (t<e),\qquad F'(t)=F(t-e)\ (t\ge e).
\end{array}
\]
Both splices are increasing. Since $m=s+2$, the window at $me$
misses $[0,s]$, and $F'$ there agrees with both initial readings.
The last window, at $e$, is the initial $x$-window at zero. This
gives the two paths on the new shell with the required common
endpoint. Other shells use their respective initial labelings until
their turn. Each unit step changes every tail word in its component
by the designated overlap, so the factorwise paths assemble into
paths in the product.

On shell $n$, its first processed traversal uses only signed sums up
to $P_{n+1}$. Every later traversal there reuses the same path or
its reverse. Before processing this shell, the range is also bounded
by $P_{n+1}$. Including window lengths and the shift of arguments in
$F'$, all ranks are within $4((P_{n+1}+1)K_n+s_n)+4$ of the
center $b_n$. This leaves the full $L_N$ padding, so the
stabilized crop witnesses apply throughout.
\end{proof}
\subsection{The degree of a finite alphabet}
\begin{lemma}\label{cmp:span}
If $f$ is a reduction to $S_D(A)$, then the stabilized matrix $T$ has
column rank $k$ and $T\mathbb R^k\cap\mathbb R^D_{\ge0}=\{0\}$,
provided the nonnegative choices of Lemma~\ref{cmp:geometry} are
included when prescribing the sizes. In particular $k\le D-1$.
\end{lemma}
\begin{proof}
In either exceptional case choose $c\ne0$ with $w=Tc\ge0$, take
$j_*$ in its support, and use the inequivalent middle-letter pair.
Start the two paths of Lemma~\ref{cmp:corridors} at any physical
site $v$ with $\min_i v_i>2K_N$. Every boundary site $v+pw$
dominates $v$, and all intermediate sites have coordinates exceeding
$J_N$. For each bit of the terminal symbol at $v+w$, continuity on
$\mathcal K$ and compactness give a finite number $l\ge N$ of
initial shells deciding that bit for every input in $\mathcal K$.
Use the paths for this $l$. The two endpoint bits agree by their
common head, so transport gives the same bit at $v$ in $f(x),f(y)$.
The lower bound on $v$ is independent of the bit. Hence $f(x),f(y)$
agree on a translated orthant although $x,y$ are inequivalent.
This contradicts reduction. A subspace missing every nonzero
nonnegative vector is a proper subspace of $\mathbb R^D$.
\end{proof}

We record the finite-alphabet consequence of the same paths when
one chart coordinate can decrease. Suppose $W$ has independent
nonnegative integral columns and no zero row. Suppose that for each
$i$ there is a prescribed pair $c,w$ with $Tc=Ww$, $c_{j_*}\ne0$,
$w_i<0$ and $w_h>0$ for $h\ne i$, with the same $j_*$ throughout.
For either pair $x,y$ and each fixed $o\in\N^D$ there is $m\in\N$
such that
\begin{equation}\label{cmp:chart-equality}
      f(x)(o+Wu)=f(y)(o+Wu) \qquad (u\ge m\mathbf1).
\end{equation}
Indeed, let $i$ maximize $u_i$ and take its prescribed pair.
Let $l$ be least with $\|u\|+K_N\le H_l$. For deep $u$ we have
$l>N$, $l\ge\|o\|$ and
\[
       u_i> H_{l-1}-K_N>(P_l+3)K_N .
\]
At the boundaries, the possibly decreasing coordinate of $u+pw$
therefore exceeds $2K_N$, and so do its other coordinates if
$\min_h u_h>2K_N$. Every row of $W$ has positive integer sum, so
the physical sites $o+W(u+pw)$ have the same lower bound.
Lemma~\ref{cmp:corridors} allows all the transports, including the
intermediate sites off the chart. At the end, $u+w\in[0,H_l]^r$
and the physical site $o+W(u+w)$ belongs to $[0,Q_l]^D$.
The common head determines the entire symbol there, by
Lemma~\ref{cmp:stabilize}. Transport in both paths yields
\eqref{cmp:chart-equality}.

\begin{theorem}\label{cmp:finite}
For $d\ge2$ and every nonempty finite alphabet $A$,
$I_d\not\le_B S_d(A)$. In particular $B_d<_B I_d$.
For every $d\ge1$, $I_{d+1}\not\le_B C_d$.
\end{theorem}
\begin{proof}
For the first claim suppose that $A_{d-1}$ reduces to $S_d(A)$.
Prescribe the choices in Lemma~\ref{cmp:geometry} with $W$ the
identity. By Lemma~\ref{cmp:span} the second part of that construction
applies to the resulting matrix. Take the inequivalent
middle-letter pair with $j_*=1$. Formula~\eqref{cmp:chart-equality}
for the identity chart and $o=0$ gives a common output tail.
Lemma~\ref{cmp:tester} proves the claimed nonreduction, and
binary alphabet inclusion is a reduction in the other direction.
For the last assertion a reduction would, by Lemma~\ref{cmp:tester},
give a reduction of $A_d$ to $C_d$, contradicting the bound $k\le D-1$
in Lemma~\ref{cmp:span}.
\end{proof}

\section{Cantor labels and countable labels}\label{alph:section}

\begin{theorem}\label{alph:collapse}
Let $d\ge2$. For every Borel homomorphism $f$ from $C_d$ to $I_d$ there are
a continuous embedding $\eta$ of $E_1$ into $C_d$ and $a\in\N^d$ such that
$T^a f(\eta(r))$ is independent of $r$. In particular $I_d<_B C_d$.
\end{theorem}

The proof uses a parametrized version of the continuity lemma. We give
$[\N]^\omega$ the topology of increasing enumerations.

\begin{lemma}\label{alph:continuous}
For any countable family of Borel maps from
$[\N]^\omega\times(2^\N)^\N$ to countable discrete spaces there are an
infinite $M\subseteq\N$ and compact Cantor sets $P_m\subseteq2^\N$ such
that all the maps are continuous on $[M]^\omega\times\prod_m P_m$.
\end{lemma}
\begin{proof}
By the parametrized Ramsey theorem of Todor\v cevi\'c, a finite Borel
coloring is constant on a product of this form \cite[Theorem~4.43]{Tod}.
The result also holds inside any prescribed
$[L]^\omega\times\prod_m Q_m$ with $L$ infinite and the $Q_m$ Cantor
sets. Indeed, one can reindex $L$ in order and identify each $Q_m$
with $2^\N$ by a homeomorphism. We use the Cantor-space formulation
in the proof of the cited theorem.

Enumerate the tests that a map takes a specified value. After $h$ stages
retain $h$ integers, an infinite reservoir above them and, in each Cantor
coordinate, a finite family of disjoint Cantor pieces. All but finitely
many coordinates have only one piece. For each subset of the retained
integers and each choice of one piece per coordinate, decide the $h$th
test by the parametrized Ramsey theorem, adjoining the chosen finite
prefix to the variable infinite set. There are finitely many decisions
to make. Each thins the shared reservoir and the participating pieces,
preserving all preceding decisions. Choose the next integer from the
reservoir and discard the integers at most that one. Split each remaining
piece in the first $h+1$ coordinates into two disjoint Cantor pieces of
diameter less than $2^{-h}$. The retained integers form $M$. The
intersection of the nested finite unions in each coordinate is a Cantor
set, since that coordinate splits at all sufficiently late stages.
On the limiting product, finitely many integer markers and finitely many
clopen choices of pieces decide each test.
\end{proof}

\begin{proof}[Proof of Theorem~\ref{alph:collapse}]
Put $k=d-1$. Attach a tag in $2^\N$ to each integer of each of the $k$
increasing triangular arrays of Lemma~\ref{cmp:tester}. All shifts
retain the tags of the surviving integers. Denote the resulting $d$
maps by $V_0,\ldots,V_k$, with $V_0$ dropping the last letter of each
incoming shell and $V_j$ dropping the first letter in component $j$ and
the last in every other component. The orbit name at
$a=(a_0,\ldots,a_k)$ records the $k$ tagged letters at positions
$(|a|_1-a_j,a_j)$ of the respective component arrays. Encode a letter
$(m,r)$ by the concatenation $0^m1r$, and interleave the $k$ binary
sequences. This yields a continuous equivariant injection into the
Cantor-alphabet shift. Indeed, varying just $a_0,a_j$ recovers every
letter of component $j$. We use $f$ also for its composition with this
injection.

For $w\in[\N]^\omega$ and $r=(r_m)_m$, form $z(w,r)$ by reading $w$
first by shell, then by component within a shell, and attaching $r_m$ to
the integer $m$. Shell $n$ in each component has length $s_n=n+1$.
Choose Borel functions $A_i,B_i$ by taking the first witnesses in a
fixed enumeration to
\[
 T^{A_i(z)}f(z)=T^{B_i(z)}f(V_i z),\qquad 0\le i\le k .
\]
Apply Lemma~\ref{alph:continuous} to these functions composed with $z$
and to the individual symbols $f(z(w,r))(u)$.

We specify finite sizes before selecting the portions of $M$ used
in each shell. Recall the sign words $\theta_{p,p}=+$ and
$\theta_{p,n+1}=\theta_{p,n}^{m_n}(\theta_{p,n}^{-1})^{m_n-1}$, where
$m_n=s_n+2$ and inversion reverses the order and all signs.
Their net sum is one and their partial sums lie in $[0,P_n]$ for
$\theta_{p,n}$, where $P_n=1+\sum_{h<n}(m_h-1)$.
Write $L_n=|\theta_{0,n}|$ and $J_n=2nL_n$.
For each list $t_1,\ldots,t_k\in[-J_n,J_n]^d\cap\Z^d$, write
$D e_j=t_j$. Use the following choices as in Lemma~\ref{cmp:geometry}.
If the kernel is nonzero, take a nonzero integer $c$ with $Dc=0$.
If $D$ is injective and its real image meets the nonnegative orthant
away from zero, take $c$ integral with $v=Dc\ge0$ nonzero, using
rational polyhedrality. In both cases take $j_*$ with $c_{j_*}\ne0$.
In the remaining case the image is a hyperplane with a strictly
positive normal. For each $i$ choose an integral $c$ for which $v=Dc$
has $v_i<0$ and $v_h>0$ for $h\ne i$, with $c_1\ne0$ in all these
choices. Indeed the required sign conditions define a nonempty
relatively open cone, and in its inverse image one can avoid $c_1=0$
and clear denominators. Set $j_*=1$ in this case.

For $n\ge1$ take $K_n$ nondecreasing, bounding
$1,J_n,\|v\|_\infty,\|c\|_1,J_n\|c\|_1$ for all the choices for the
finitely many such lists, and put $K_0=1$. Choose increasing integers
$H_n>(P_{n+1}+4)K_n$ and put
\[
 b_n=20(P_{n+1}+s_n+2)(K_n+1)+10(L_n+1).
\]
From $M$ take successive disjoint sets $I_{j,n}$ of $2b_n+1$ integers,
in the order in which $z$ reads its words. The possible integer arrays
obtained by taking $s_n$ letters from each $I_{j,n}$ form a compact
product $K$. On $K\times\prod_m P_m$ a finite cover by cylinders decides
the finitely many vector-valued witness functions. Fix defaults
$r_m^0\in P_m$. In the finitely many tag coordinates read by the
cover, restrict $P_m$ to the cylinder of its default at the largest
depth used there. These smaller sets are again Cantor sets. The
witnesses now depend only on the integer words of finitely many
shells. Choose $N\ge1$ such that shells $n<N$ decide all witnesses
and all witness coordinates are at most $N$.

Fix words, with default tags, in the shells $n<N$ admitting a closed
walk of signs $\theta_{0,N}$. To recall the construction, on passing
from $n$ to $n+1$ repeat or reverse each previously closed walk as
specified by the sign word. In the new shell, read windows of length
$s_n$ at the current partial sum in the ordered labeling $t\mapsto t$.
At the turnaround $m_n$, switch to the labeling $t\mapsto t-1$ for
$t<m_n$ and $t\mapsto t$ otherwise. The window at the switch agrees
and the final window at $1$ is the original one at $0$. A translation
places these ranks in $I_{j,n}$. Remove $L_N$ ranks from each end of
$I_{j,n}$ for $n\ge N$, leaving its core.

A positive $j$-step fixes the head $n<N$ and every component other
than $j$, and slides each tail word of component $j$ forward in its
core. Here a slide takes the first length-$s_n$ window of a tagged
increasing word of length $s_n+1$ to its last one. Each $j$-step can be
realized by $\theta_{0,N}$. Traverse the closed head walks in component
$j$ and in each tail shell extend the word witnessing its slide into
the spare ranks, using default tags on the added integers. Follow the
windows at the successive partial sums. Each intermediate array
belongs to the compact product. For an individual forward slide on
all shells, its endpoints $z,z'$ satisfy $V_j z=V_0 z'$. Consequently
the outputs have equal translates by $A_j(z)+B_0(z')$ on the first
side and $A_0(z')+B_j(z)$ on the second. The heads at each stage are
fixed, so these witnesses are independent of the tail words and tags.
Swapping the pair handles an inverse slide. Adding witnesses along
the walk gives $a_j,b'_j\in[0,J_N]^d$ such that a positive $j$-step
carries the symbol at $u$ to the same symbol at $u+t_j$, with
$t_j=b'_j-a_j$, whenever $u\ge a_j$. A reverse step uses $-t_j$ and
requires $u\ge b'_j$.

For each $l$ the restriction of $f(z(w,r))$ to $[0,H_l]^d$ is a
continuous discrete-valued map on the compact product. A finite
cylinder cover therefore supplies a number $D_l$ such that, for the
\emph{same} integer array, agreement through the first $D_l$ bits in
all tag coordinates gives agreement throughout that box. Take $D_l$
nondecreasing. For $m\in I_{j,n}$ let $Q_m$ be the relatively clopen
Cantor set of remaining tags agreeing with $r_m^0$ on those first
$D_n$ bits.

Choose $j_*$ and the pairs $(c,v)$ for the actual $t_j$ constructed
above. In every tail shell use ranks $F_n(q)=b_n+4q$,
$0\le q<s_n$, numbering ranks from zero. Let $x$ use the default
tags throughout. In component $j_*$ and each shell $n\ge N$ allow
the tag of the integer at $q=\lfloor(s_n-1)/2\rfloor$ to vary in
its $Q_m$, keeping every other tag fixed. These arrays, denoted $y$,
give a continuous copy of $E_1$ by identifying each variable Cantor
set with $2^\N$. Eventual equality gives a common future by deleting
the finitely many affected shells. Conversely equal translates compare
the same original shell since different shells have disjoint integers.
In every sufficiently late shell the middle letter survives both
fixed crops. Its unique integer forces the two tags there to agree.

Fix such a $y$, a chosen $(c,v)$ and $l\ge N$. Write $\sigma_c$ for
the component-step word that executes $c_j$ signed steps in component
$j$, in increasing order of $j$. Replace the signs in $\theta_{N,l}$
by $\sigma_c$ or its inverse. We construct paths of this type from
$x,y$ whose integer arrays agree at every step. At the endpoints
both arrays have the words and tags of $x$ in shells $n<l$. At the
boundaries of substituted words the local window position in component
$j$ is $ep$, where $e=c_j$ and $p$ is the scalar partial sum. Inside
a substituted word that position varies monotonically. In every
unprocessed shell use windows from $F_n(t)=b_n+4t$ at these positions,
preserving the original tag of each integer whenever it is present and using the default tag on new integers.
This supplies the paths for $l=N$.

For the induction from $l=n$ to $l=n+1$, take $m=m_n$ copies of the
old schedule followed by $m-1$ inverses. In previously processed
shells use the old $y$-path on the first traversal from $y$, and the
old $x$-path or its reverse for every subsequent traversal on both
sides. This is possible because the old endpoints there equal the
starting words of $x$. In the new shell, components with $e=0$ stay
fixed and already agree, since $c_{j_*}\ne0$. For $e\ne0$ use the
two original labelings until the turnaround $me$. On the return use
default tags on both sides and the strictly increasing labeling
\[
 F'_n(t)=
 \begin{cases}
 F_n(t-e),& e>0,\ t<me,\ \text{or }e<0,\ t\ge e,\\
 F_n(t),&\text{otherwise}.
 \end{cases}
\]
At $me$ the new window equals the old one, with default tags. For
$e>0$ it lies strictly past the starting window, and for $e<0$ we
have $me+s_n-1<e$. At the terminal position $e$ the new window is
the initial window of $x$. This proves the induction. A shell $n$
uses fresh ranks only up to $\theta_{N,n+1}$, since later walks in
that shell repeat portions already constructed. Every argument of
$F_n$ used in it has absolute value at most
$(P_{n+1}+1)K_n+s_n$, including the offset in $F'_n$ and the length
of a window. Thus the chosen $b_n$ places all ranks in the core.

At the endpoints the integer arrays are identical. The tags agree
on shells $n<l$. On the remaining shells every difference agrees
through the first $D_n\ge D_l$ bits. Assign the same defaults to
unused integers in the two parameter sequences. The images of the
endpoints therefore agree on $[0,H_l]^d$.

Finally take $\min_i u_i>H_N+2K_N$ and let $l$ be least with
$\|u\|_\infty+K_N\le H_l$, so $l>N$. If there is a single chosen
pair, use it. Otherwise take the pair whose decreasing coordinate
$i$ maximizes $u_i$. The sites at the boundaries of substituted
words are $u+pv$, with $0\le p\le P_l$. Interior sites are within
$J_N\|c\|_1\le K_N$ of their starting boundary site. All coordinates
with nonnegative drift therefore stay above $J_N$. In the decreasing
coordinate, if present, minimality gives
\[
 u_i>H_{l-1}-K_N>(P_l+3)K_N .
\]
Thus every step comparison is valid on both paths. The terminal
site $u+v$ belongs to $[0,H_l]^d$, where the endpoint images agree.
Transport back along the paths gives $f(y)(u)=f(x)(u)$. The lower
bound on $u$ works for the whole copy of $E_1$. A reduction cannot
identify its inequivalent members. The forward reduction $I_d\le_B C_d$
uses a letterwise injection $\N\to 2^\N$.
\end{proof}

For every standard Borel alphabet $A$ with at least two elements,
the degree in dimension $d$ is therefore determined by the cardinality
of $A$ up to the three possibilities in Theorem~\ref{main:hierarchy}.
Every finite alphabet embeds into binary blocks of a fixed length with
a recognizable boundary. The construction for arbitrary finite
alphabets is given in Section~\ref{sec:low}.
For infinite alphabets, a Borel bijection with $\N$ or $2^\N$ acts
on the letters and commutes with all the shifts.

\section{Periods and affine hyperplanes}\label{sec:periods}

Write $\mathbf1=(1,\ldots,1)$ in the relevant dimension. A set of sites
is \emph{cofinal} if it meets $n\mathbf1+\N^D$ for every $n$.
For $h\in\Z^D$ put $h=h^+-h^-$, taking the positive and negative
parts coordinatewise. The group of eventual periods of an array $x$ is
\[
 P_x=\{a-b:a,b\in\N^D,\ T^a x=T^b x\}.
\]
It is a subgroup by composition of witnesses. It is unchanged by
translation and hence by common futures. The map $x\mapsto P_x$ is Borel
and takes only countably many values, since subgroups of $\Z^D$ are
finitely generated.

\begin{lemma}\label{lem:period-rank}
Fix a standard Borel alphabet $A$ and a subgroup $P\leq\Z^D$. Put
$r=\operatorname{rank}(\Z^D/P)$. On $\{x:P_x=P\}$ the relation
$E_D^A$ is smooth if $r=0$. If $r>0$ it reduces to the free part of
$C_r$.
\end{lemma}
\begin{proof}
Put $G=\Z^D/P$, let $\pi$ be the quotient map and put $S=\pi(\N^D)$.
First move each array to a forward translate that factors through $S$.
Indeed the monoid of pairs $(a,b)\in\N^{2D}$ with $\pi(a)=\pi(b)$ is
generated by its coordinatewise minimal nonzero elements. There are
finitely many by Dickson's lemma, and subtraction of a smaller such
pair proves generation by induction on the coordinate sum. For each
generating pair, $a-b\in P_x$ gives
$T^{a+n\mathbf1}x=T^{b+n\mathbf1}x$ for some $n$ by padding a
witness of that period. Take the least $n$ working for all generators.
It is Borel. The equality then holds for every pair in the monoid,
so the crop gives an array on $S$. Common futures there are precisely
common futures of the cropped arrays, since all shifts in $S$ lift.

Fix a splitting $G=\Z^r\oplus F$ with $F$ finite, and let $K$ be the
real cone spanned by the projections of $S$ to $\Z^r$. Define
$U=(K\cap\Z^r)\times F$. There is a $c\in S$ with $c+U\subseteq S$.
In fact, for $(u,f)\in U$, express $u$ as a nonnegative real
combination of the projections of the $D$ generators of $S$, and
subtract the combination of the actual generators with coefficients
rounded down. The remainders lie in a bounded set of lattice points
times $F$. Each of the finitely many remainders is a difference
$s_i-t_i$ with $s_i,t_i\in S$, so $c=\sum_i t_i$ works.
Replace $z\in A^S$ by $\bar z\in A^U$, where $\bar z(u)=z(c+u)$.
An equality of two crops on $S$ persists on $U$ since $c+U\subseteq S$.
Conversely, equality on $U$ at $p,q\in U$ implies equality on $S$
at $c+p,c+q$ by restriction. In particular it forces $p-q=0$ in
$G$ for a self-comparison of an array from the given stratum.

Pass to the quotient of $A^U$ by the global $F$-translations.
It is standard Borel, as each finite orbit can be coded by its least
member in a fixed Borel linear order. Equality in the quotient lifts
to equality of arrays after a translation by one element of $F$.
The resulting action of $K\cap\Z^r$ on the quotient therefore gives
a reduction and has no nonzero self-displacements on the image.
For $r=0$ equality in this quotient already classifies the relation.

For $r>0$ the cone $K$ has nonempty interior. Choose an integral
basis $v_1,\ldots,v_r$ in its interior by dividing an interior
lattice vector by its content, extending the primitive vector to a
basis, and adding large multiples of it to the other basis members.
Write $Vq=\sum_j q_jv_j$ and $v=V\mathbf1$. Any equality witnessed
at $s,t\in K\cap\Z^r$ is also witnessed at $V(n\mathbf1+k)$
and $V(n\mathbf1)$, where $Vk=s-t$ and $n$ is sufficiently large.
Indeed $nv-t\in K\cap\Z^r$ and $n\mathbf1+k\ge0$.
Record at site $q\in\N^r$ an injective Borel real code for the
$Vq$-translate of the quotient state. Equality of two entries
witnesses a common future, while the preceding calculation shows
that every common future gives equal crops of names. A self-comparison
requires $Vq=Vq'$ and hence $q=q'$. This proves freeness.
\end{proof}

\begin{lemma}\label{lem:free-replacement}
For $d\ge1$, $C_d$ reduces to its free part.
The nonfree part of $E_D^A$ reduces to $C_{D-1}$ for $D\ge2$.
\end{lemma}
\begin{proof}
Apply Lemma~\ref{lem:period-rank} on the countably many period strata.
A free rank-$r$ name with $1\le r\le s$ can be placed in a free
rank-$s$ array by writing $(z(u),v)$ at $(u,v)\in\N^r\times\N^{s-r}$.
Equal crops must have the same translation on the new axes. On a
smooth stratum use $(q(x),u)$ at site $u$, where $q$ is a classifier.
In both constructions include the stratum index as a constant part
of each letter and use a Borel injection of the resulting alphabet
into $2^\N$. For the first assertion take $s=d$, keeping the free
stratum itself. For the second take $s=D-1$.
\end{proof}

\begin{lemma}\label{lem:missing-plane}
Let $T$ be a free Borel $\N^D$-action, $D\ge2$, with a Borel family
of sets $M(x)\subseteq\N^D$ such that
$M(T^a x)=\{u:a+u\in M(x)\}$. Let $L:\Z^D\to\Z$ be a linear
form with coefficients of both signs. On the invariant Borel set
where $M(x)$ is cofinal and $M(x)\cap L^{-1}(m)$ is noncofinal for
every $m\in\Z$, the common-future relation reduces to $C_{D-1}$.
\end{lemma}
\begin{proof}
A bounded band of $L$-values misses all sufficiently deep marks.
At least one sign of $L$ contains cofinal marks. Under a witness
$T^\alpha x=T^\beta y$ the sufficiently deep marks correspond by
$u\mapsto u-h$, $h=\alpha-\beta$. Translation adds a constant to
$L$, so the cofinal signs are invariant. Choose the first such sign,
orient $L$ accordingly, and keep the marks on which $L>0$.
Deep retained marks still correspond in both directions.
All subsequent tests of cofinality and integer limits use countably
many Borel conditions.

Write $L(u)=\sum_{p\in P}a_pu_p-\sum_{j\in J}b_ju_j$ with positive
coefficients. We induct on $|P|$, allowing a cofinal family of retained
marks with the same eventual correspondence under every witness.
The following selection rule will be used twice. Suppose an integral
linear map $Q:\Z^D\to\Z^{D-1}$ has retained candidates
$u$ with $Q(u)\ge q$ at every threshold $q\in\N^{D-1}$, and
their minimum physical coordinate tends uniformly to infinity as
$\min_i q_i\to\infty$. Select the candidate of least coordinate sum,
breaking ties lexicographically, and record an injective real code for
$T^u x$ at $q$. The rule is Borel. Given a witness of lag $h$,
take two nonnegative target crops with difference $Q(h)$ and pad
both by a common large diagonal vector. At every subsequent threshold
the candidate sets now correspond exactly by $u\mapsto u-h$,
and this translation preserves their order. The chosen states
therefore agree. Conversely a single equality of coded states gives
a common future.

If $P=\{i\}$, take $Q$ to forget coordinate $i$. Cofinality supplies
candidates and $L>0$ forces $a_i u_i>b_j u_j$ for any fixed $j\in J$.
This proves the required depth estimate. If $|P|>1$, choose $i\in P$
and $j\in J$, and put
\[
\begin{aligned}
 D_0(u)&=b_j u_j-\sum_{p\in P\setminus\{i\}}a_pu_p,\\
 \lambda(x)&=\lim_{n\to\infty}
       \sup\{D_0(u): u\text{ retained},\ u\ge n\mathbf1\}.
\end{aligned}
\]
Under our witness, $\lambda(x)=\lambda(y)+D_0(h)$ in the extended
integers. If $\lambda=+\infty$, take for thresholds the coordinates
outside $\{i,j\}$ together with $D_0(u)$. Candidates exist by the
definition of the limit, and both $b_j u_j\ge D_0(u)$ and
$a_i u_i>D_0(u)$. The selection rule applies.
If $\lambda=-\infty$, retain the marks on which $-D_0>0$ and replace
$L$ by $-D_0$. This preserves cofinality and eventual correspondence,
and the positive coefficient set is now $P\setminus\{i\}$.

It remains to treat a finite $\lambda$. Put $H=\ker D_0$.
Since $D_0$ has both signs, $H$ has a strictly positive integral
vector. As in the preceding basis construction choose a basis of $H$
of strictly positive vectors and let $V$ have those vectors as
columns. Every finite value $\lambda(x)$ belongs to $D_0(\Z^D)$,
as the defining suprema eventually equal this integer and are attained.
Choose a Borel $b(x)\in\N^D$ with $D_0(b(x))=\lambda(x)$ by first
choosing an integral lift and then adding a sufficiently large positive
kernel vector. At site $q$ record the state $T^{b(x)+Vq}x$.
For a witness of lag $h$ we have $h-b(x)+b(y)\in H$.
Choose target crops whose difference has this image under $V$ and
pad both until the physical exponents dominate $\alpha,\beta$.
The codes agree there and throughout the remaining orthant.
Equality of coded states reflects a common future as before.
The signs and limit cases give finitely many invariant branches
of this induction. Include their index in each letter.
\end{proof}

For a free binary array $x$ put
\[
 M_h(x)=\{u\in\N^D:x(u+h^+)\ne x(u+h^-)\}.
\]
This is cofinal for each $h\ne0$, since an eventual absence of
disagreements would give a period. Let $Y_D$ consist of the free
arrays such that for each integral form $L$ with coefficients of
both signs and each $0\ne h\in\ker L$ there is an $m$ with
$M_h(x)\cap L^{-1}(m)$ cofinal. Write $R_D=B_D\restriction Y_D$.
These countable tests are Borel. Invariance follows because a common-future
witness translates all sufficiently deep discrepancies and changes
the level $m$ by a fixed integer.
The set $Y_D$ is comeager. For fixed $L,h$ as above and fixed $n$,
choose a strictly positive integral $v\in\ker L$. Any finite pattern
can be extended to give opposite bits at $kv+h^+$ and $kv+h^-$ for
some $kv\ge n\mathbf1$. This is an open dense condition. Intersect
over $L,h,n$ and with the free part, which is comeager by the same
two-site argument for each possible period.

\begin{lemma}\label{lem:residual-sum}
For $d\ge2$ and $D=d+1$ we have $B_D\sim_B C_d\sqcup R_D$.
\end{lemma}
\begin{proof}
The nonfree part reduces to $C_d$ by Lemma~\ref{lem:free-replacement}.
On the free complement of $Y_D$ apply Lemma~\ref{lem:missing-plane}
to the first offending $(L,h)$ in a fixed enumeration. This choice
is constant on classes. Including its index in every output letter
combines these reductions. On $Y_D$ use the identity into the other
summand.

Conversely $C_d\le_B B_D$ by \cite[Lemmas~10.9--10.10]{Sch}.
To put two disjoint copies of $B_D$ inside $B_D$, append the summand
bit to every letter and pack the four letters as binary blocks
$1110b_1 0b_2 0$ along the first axis. Here $b_1,b_2$ are the data
bits. The word $111$ occurs precisely at block starts, so equal crops
must have the same phase. Advancing both to a block boundary recovers
a genuine crop of the tagged arrays. This proves the reverse reduction.
\end{proof}

\section{Nonreducibility to the residual part}\label{cmp:residual-section}
We use the residual set $Y_D$ defined by cofinal disagreements on
affine hyperplanes. We give the geometric observation needed to
detect these disagreements.

\begin{lemma}\label{cmp:charts}
Let $H\subseteq\mathbb R^D$ be a rational linear subspace of
dimension $r\ge1$ containing a strictly positive vector. There are
finitely many nonnegative integral $D\times r$ matrices $W$ of
rank $r$ with image $H$ and no zero row, such that the cones
$W\mathbb R^r_{\ge0}$ cover $H\cap\mathbb R^D_{\ge0}$ and have a
common strictly positive lattice point in all their relative interiors.
If $z_n\in\N^D$ lie in one affine translate of $H$ and
$\min_i(z_n)_i\to\infty$, there are one such $W$, a fixed
$o\in\N^D$ and a subsequence $z_{n_h}=o+Wu_h$ with $u_h\in\N^r$
and $\min_i(u_h)_i\to\infty$.
\end{lemma}
\begin{proof}
Intersect the cone with the coordinate-sum-one hyperplane. Its
section is a rational polytope of dimension $r-1$. If $r=1$ take
the single ray. Otherwise choose a rational relative interior point
$p$ with positive coordinates and triangulate the boundary rationally.
For each maximal boundary simplex $F$, choose a rational relative
interior point $z_F$ of $F$ and extend the segment from $z_F$
through $p$ a little beyond $p$ to a rational point $p_F$ still
inside the polytope. The simplex $\operatorname{conv}(F,p_F)$
contains $p$ in its relative interior. These simplices cover the
polytope, since every segment from $p$ to a point of $F$ lies in
the corresponding simplex. The cones over the simplices have the
required integral ray matrices. Rescale $p$ to a lattice point,
also denoted by $p$. Its strict positivity precludes a zero row.

Fix $z_0$ in the affine plane from the sequence. Along a subsequence
we may subtract $z_0$ and increasing multiples $h p$ from $z_{n_h}$
while retaining nonnegativity. One cone contains infinitely many
remainders. Since $W^{-1}p$ in this cone's coordinates is strictly
positive, every coordinate of $W^{-1}(z_{n_h}-z_0)$ tends to infinity.
The lattice $W\Z^r$ has finite index in $H\cap\Z^D$.
Pass to a single coset for $z_{n_h}-z_0$, take one of its actual
sequence points as $o$, and discard finitely many terms. The chart
coordinates of $z_{n_h}-o$ are then nonnegative integers and tend
to infinity in every coordinate.
\end{proof}

\begin{theorem}\label{cmp:residual-nonreduction}
For $d\ge2$, $I_d\not\le_B R_{d+1}$.
\end{theorem}
\begin{proof}
Put $D=d+1$ and $k=d-1$. Suppose that $f$ reduces $A_k$ to
$B_D\restriction Y_D$. We specify its finite choices before applying
Lemma~\ref{cmp:stabilize}. For each matrix with columns bounded by
$J_n$, include the nonnegative choice when one exists. Otherwise its
column space $K$ has dimension $d-1$ and contains no nonzero
nonnegative vector. The rational hyperplane
\[
                       H=K+\mathbb R(1,\ldots,1)
\]
has dimension $d$ and contains a strictly positive vector.
Take all the finitely many charts $W$ of Lemma~\ref{cmp:charts} for
this $H$. For each chart and each of its $d$ coordinates prescribe
the integer pair of Lemma~\ref{cmp:geometry}. Take the bounds,
alphabet sizes and reading radii for this entire finite list at
stage $n$.

For the stabilized matrix of $f$, Lemma~\ref{cmp:span} gives the
second case. Use the genuine slide pair with $j_*=1$.
The sites of $f(x)$ and $f(y)$ agree synchronously far enough out
on every translated chart as in \eqref{cmp:chart-equality}. The same
pair $x,y$ works for all charts and offsets. Moreover the actual
slide gives
\[
                     f(x)(v)=f(y)(v+t_1)
             \qquad(v\text{ sufficiently deep in }\N^D),
\]
and $t_1\ne0$ by column independence. Since $t_1\in H$ and
$f(y)\in Y_D$, there are $a_n$ in one affine $H$-plane, tending
to infinity in every coordinate, with
$f(y)(a_n+t_1^-)\ne f(y)(a_n+t_1^+)$.
The sequence $a_n+t_1^-$ is cofinal in the same sense and still
lies in an affine $H$-plane. By Lemma~\ref{cmp:charts} a subsequence
lies arbitrarily deep in one fixed translated chart. On its tail,
\eqref{cmp:chart-equality} and the actual slide yield
\[
        f(y)(a_n+t_1^-)=f(x)(a_n+t_1^-)=f(y)(a_n+t_1^+),
\]
a contradiction. Now apply Lemma~\ref{cmp:tester}.
\end{proof}

\section{Products with eventual equality and lower bounds for the residual}
\label{sec:low}

Use the disagreement sets $M_h(x)$ of Section~\ref{sec:periods} for arrays
over any alphabet.
Let $Y_s^*$ consist of the arrays for which, for every $h\ne0$ and every
rational hyperplane $H\subseteq\mathbb R^s$ meeting the strictly positive
orthant, some translate of $H$ contains a cofinal subset of $M_h(x)$.
Here $h$ may be arbitrary relative to $H$. In dimensions $s\ge2$ this
condition implies freeness. It is Borel and invariant under common futures.
Indeed changing the origin of an array translates the level containing
a cofinal set of disagreements, and a cofinal set remains cofinal after a crop.
For binary arrays in dimensions $s\ge3$, $B_s\restriction Y_s^*$ is a subrelation of $R_s$.

We shall use the following binary representation for a finite alphabet.
Represent each letter by $m\ge1$ bits $p_1,\ldots,p_m$ and replace it,
in the first coordinate, by the block
\[
             1^L\,0\,p_1\,0\,p_2\,0\,\cdots\,p_m\,0,\qquad L=2m+1.
\]
Its length is $2L$. For each nonzero displacement modulo $2L$, some two
residues separated by that displacement carry forced opposite bits.
Indeed the differences between residue $L$ and the residues $0,\ldots,L-1$,
in both orders, give all nonzero residues. Thus equal crops must have
the same phase. Extending them to the next block boundary recovers equal
crops of letters. The converse follows by scaling the witnessing crops.
This representation also preserves $Y_s^*$. For a displacement of
incompatible phase, translate a strictly positive integral ray parallel to
the prescribed $H$, with step divisible by $2L$, to a phase giving
forced opposite bits. For compatible phase, let $J$ dilate the first
coordinate by $2L$ and write the displacement as $Jh$. A translate of
$J^{-1}H$ contains cofinally many $h$-disagreements of the letter array.
One of the $m$ bits differs on a cofinal subset. Applying $J$ and
adding the offset of this bit gives the required translate of $H$.

\begin{lemma}\label{low:polygon}
For $r\ge1$, the free part of $C_r$ admits a continuous injective
reduction into $B_{r+2}\restriction Y_{r+2}^*$. In particular
$C_r\le_B B_{r+2}\restriction Y_{r+2}^*$.
\end{lemma}

\begin{proof}
Put $D=r+2$. We first construct an integral injection
$\Phi:\Z^r\to\Z^D$ and a map $\mu:\N^D\to\N^r$ satisfying
\[
 \begin{aligned}
 \mu(a+\Phi v)&=\mu(a)+v &&(a,a+\Phi v\in\N^D),\\
 \min_i\mu(a)_i&\longrightarrow\infty
     &&\text{as }\min_i a_i\longrightarrow\infty.
 \end{aligned}
\]
We also require $\mu(a+nw)$ to stabilize for $w\ge0$ supported on any two
cyclically adjacent coordinates. Take a rational convex $D$-gon with the
origin in its interior, written in cyclic side order as
$c_i+N_i t\ge0$ for $t\in\mathbb R^2$. Such a polygon is obtained, for
example, from the convex hull of $D$ rational points on the parabola by
translating their barycenter to the origin. Take the rows $N_i$ as the rows
of $N$ and choose a rational $D$-by-$r$ matrix $A$ whose columns form a
basis for $\ker N^\top$. For each adjacent pair $P$ let $\bar P$ denote
its complement. The square matrix $A_{\bar P}$ is invertible. A dependence
among its rows would extend by zero on $P$ to a nonzero vector in
$\ker A^\top=\operatorname{im} N$, whereas the two rows of $N$ on $P$
are independent.

Put $p=A^\top c$. At the vertex determined by $P$, the slack vector $c+Nt$
vanishes exactly on $P$. Its other entries are positive, and their
transpose is $p^\top A_{\bar P}^{-1}$. Choose an invertible rational
matrix $E$ whose rows are so close to $p^\top$ that all the matrices
$E A_{\bar P}^{-1}$ have positive entries. Clear denominators to obtain
$\Phi=bAE^{-1}$ integral with $b>0$, and write
$L_P=b^{-1}E A_{\bar P}^{-1}$. Then $L_P(\Phi v)_{\bar P}=v$.
Let $\mu(a)$ be the coordinatewise floor of the coordinatewise minimum
of $L_Pa_{\bar P}$ over the adjacent pairs. The preceding identity
gives translation by $v$, and positivity gives the asserted growth.
If $w\ge0$ is supported on $P$, then $\mu(a+nw)$ is nondecreasing
and bounded above by $L_Pa_{\bar P}$, so it stabilizes. For $w\ne0$
of this kind, $w\notin\Phi\mathbb R^r$ by invertibility of $\Phi_{\bar P}$.

Let $\pi:\Z^D\to G=\Z^D/\Phi\Z^r$ be the quotient. Choose
$\rho:G\to\N$ and $b_0:G\to 2$ so that on every ray
$g+nq$ with $q$ of infinite order, $\rho$ takes each value arbitrarily
far out, and, for each $k\ne0$ in $G$,
$b_0(g+nq)\ne b_0(g+nq+k)$ arbitrarily far out. To do this, enumerate
all requirements with all lower bounds on $n$. At a finite stage each
previously used argument of a table forbids only finitely many values of
$n$, so one can make the required assignments at fresh arguments.

Fix a continuous injection $e$ of the compact space of Cantor-valued
$r$-arrays into $2^\N$. Define a two-bit array by
\[
             Z_x(a)=
   \bigl(b_0(\pi a),\, e(T^{\mu(a)}x)(\rho(\pi a))\bigr).
\]
If $T^\alpha x=T^\beta y$ and $v=\alpha-\beta$, choose two physical
crops differing by $\Phi v$. Pad both equally until $\mu$ dominates
$\alpha$ and $\beta$ respectively throughout the two orthants.
Corresponding exponents then differ by $v$, so the two output crops
agree. Conversely suppose two output crops agree with displacement $h$.
If $\pi h\ne0$, read the first bit along a ray of strictly positive
integral direction outside $\Phi\mathbb R^r$. Its projection has infinite
order, giving a contradiction. Thus $h=\Phi v$. Read the two crops along
parallel first-coordinate rays starting at their origins. Their exponents
stabilize to values with difference $v$, since the first axis belongs
to an adjacent pair. The projected ray has infinite-order step, so every
bit of the two stabilized states is read. The states agree. With both
crops at zero the exponents on this ray are identically zero, which also
proves injectivity. Continuity follows coordinate by coordinate.

Fix a free $x$, a rational hyperplane $H$ meeting the positive orthant,
and $h\ne0$. If $\pi h\ne0$, there is a strictly positive integral
$p'\in H$ outside $\Phi\mathbb R^r$, since $\dim H=r+1$. The first
bits then differ at $np'+h^+$ and $np'+h^-$ for arbitrarily large $n$.
If $h=\Phi v$, choose $0\ne w\in H\cap\N^D$ supported on an adjacent
pair. Indeed a defining integral form of $H$ has a zero coefficient or
has opposite signs in two cyclically adjacent positions. Take any
strictly positive integral $p'\in H$. For each $n$ consider the sites
$a=np'+jw$. The exponents $\mu(a+h^+)$ and $\mu(a+h^-)$ stabilize as
$j$ grows. Their difference is $v\ne0$, so the resulting states of
$x$ are distinct. Since $\pi w$ has infinite order, some $j$ after
stabilization reads a bit distinguishing these states. The sites $a$
so obtained belong to $H$ and dominate $np'$. This proves the required
cofinality. Applying the binary representation above completes the
continuous embedding. Lemma~\ref{lem:free-replacement} gives the
assertion for the full relation.
\end{proof}

\begin{lemma}\label{low:labels}
Let $X$ be a full quadrant shift over a compact metrizable zero-dimensional
alphabet, and let
\[
 K_x=\bigcap_{n\ge0}
 \overline{\{T^u x:u\in n\mathbf1+\N^d\}}\subseteq X .
\]
On the set where $K_x$ is infinite there is a Borel function
$\lambda:X\supseteq\{x:|K_x|=\infty\}\to\N$ such that
$\{\lambda(T^u x):u\in a+\N^d\}=\N$ for every $a\in\N^d$.
If $K_x$ has $k<\infty$ elements then $T_i^{k!}$ fixes each element
of $K_x$ for every coordinate shift $T_i$.
\end{lemma}

\begin{proof}
The nonempty compact field $K_x$ is invariant under shifts and common
futures. A clopen set meets $K_x$ exactly when its locations in the
orbit of $x$ are cofinal, so the compact field is Borel.
Each $T_i$ maps $K_x$ onto itself. To obtain a predecessor of $z\in K_x$,
take $T^{u_j}x\to z$ with $\min u_j\to\infty$ and take a convergent
subsequence of $T^{u_j-e_i}x$. On a finite $K_x$ this proves the claim.
For infinite $K$ choose successively pairwise disjoint basic clopen sets
$U_j(K)$, each meeting $K$ and leaving infinitely many points in the
clopen remainder. Such a choice exists by separating two points of the
remainder and retaining an infinite side. Taking the first suitable
basic set is Borel, since infinitude of a compact set is witnessed by
arbitrarily large finite families of disjoint clopen sets meeting it.
Set $\lambda(z)=j$ on $U_j(K_z)$, and use zero if none applies.
Invariance of the compact field gives the conclusion.
\end{proof}

\begin{theorem}\label{low:product}
For every $d\ge1$ one has $C_d\times E_1\le_B B_{d+1}$.
\end{theorem}

\begin{proof}
Fix a binary word $b$ on $\N$ such that for all $k\ne0$ and all
arithmetic rays $s+np$ with $p>0$, arbitrarily large $n$ satisfy
$b(s+np+k^+)\ne b(s+np+k^-)$. Countably many assignments on
fresh pairs construct such a word. Let $j(t)$ be the exponent of $2$
in $t+1$. Each of its level sets is unbounded. The two bits
\[
                     \bigl(x(u)(j(t)),\,b(t)\bigr)
                    \qquad ((u,t)\in\N^{d+1})
\]
already give $C_d\le_B B_{d+1}$ after binary representation.
The second bit forces a common vertical crop and the first then reads
every bit of every pair of aligned spatial letters.

By Lemma~\ref{lem:free-replacement} we may take the source $x$ free.
Write $a=(a_t)_{t\in\N}$ for the $E_1$ coordinate.
When $K_x$ is infinite, append to the two bits above the third bit
\[
                              a_t(\lambda(T^u x)).
\]
Source witnesses align the spatial crops, and taking $t$ sufficiently
large discards all unequal parameters. Conversely, equal output crops
give equal spatial futures with the same vertical crop. By
Lemma~\ref{low:labels}, every value of $\lambda$ occurs on these matched
futures, so at each surviving $t$ all bits of the two reals agree.

When $K_x$ is finite let $m=|K_x|!$ and $v=me_1$. For each fixed bit
layer $i$ the $v$-disagreements vanish on a sufficiently deep orthant.
Otherwise a cofinal sequence of disagreements would give, by compactness,
a point $z\in K_x$ with $z(0)(i)\ne z(v)(i)$, contrary to
Lemma~\ref{low:labels}. Freeness ensures a disagreement on some layer in
every crop. Consequently
\[
 h(z)=\min\{i:(\exists w\in\N^d)\ z(w)(i)\ne z(w+v)(i)\}
\]
is defined for every forward state $z$ of $x$, using the same $m$, and
$h(T^u x)\to\infty$ uniformly as $\min u_i\to\infty$. Encode at $u$
the following data in a single Cantor letter.
\[
            \bigl(T^u x,\ h(T^u x),\
                    (a_{h(T^u x)+j})_{j\ge0}\bigr).
\]
All operations are Borel. Equal source futures and eventual equality
of the parameters give equal output crops after padding, by the growth
of $h$. Conversely a single equality of these letters gives a common
future and identical parameter suffixes starting at the same index.
This reduces the product on the finite-$K_x$ piece to $C_d$.
Use the two-bit reduction above, pad to a common alphabet, add a constant bit distinguishing the
two invariant pieces, and apply binary representation.
\end{proof}

In particular $B_2\sim_B E_1$. Fixing the $C_1$ coordinate in
Theorem~\ref{low:product} gives the lower bound. Schneider's planar
theorem and the characterization of hypersmoothness give the upper
bound \cite[Corollary~5.10 and Theorem~6.24]{Sch}.

\begin{theorem}\label{low:resproduct}
For every $d\ge2$,
\[
                     B_d\times E_1\ \le_B\
                     B_{d+1}\restriction Y_{d+1}^*\
                     \le_B R_{d+1}.
\]
\end{theorem}

\begin{proof}
First we show that $B_d\le_B B_{d+1}\restriction Y_{d+1}^*$.
The complement of $Y_d^*$ reduces to $C_{d-1}$. Indeed the nonfree
arrays are covered by Lemma~\ref{lem:free-replacement}. On the free
complement choose the first failing pair $(h,H)$ in a fixed enumeration.
The field $M_h(x)$ is covariant and cofinal there, and no translate of
$H$ carries cofinally many marks. Lemma~\ref{lem:missing-plane} applies.
The choice of pair is invariant, and a constant tag in the Cantor
alphabet combines the countably many reductions. Lemma~\ref{low:polygon}
now places this piece in $B_{d+1}\restriction Y_{d+1}^*$.

For $x\in Y_d^*$ put $Z_x(u,t)=(x(u),b(t))$ with $b$ as in the
preceding proof. Its common futures are exactly those of $x$, since
the second bit forces equal vertical crops. Fix a target hyperplane
$L(u)+ct=0$ containing a strictly positive vector. For a displacement
$(v,k)$ with $k\ne0$, the second bit gives cofinal disagreements along
the multiples of a strictly positive integral vector in the plane.
If $k=0$ then $v\ne0$. For $c=0$, $L$ has coefficients of both signs.
Use the cofinal $v$-disagreements of $x$ on one $L$-level and take $t$
tending to infinity. If $c\ne0$, the coefficient vector of $L/c$ has a
negative entry. Choose a linear form $\gamma$ with strictly positive
rational coefficients such that $M=L/c+\gamma$ has coefficients of
both signs. This can be done by adding a small positive coefficient at
one negative entry and a large one at a different coordinate, since
$d\ge2$. Apply the definition of $Y_d^*$ to an integral multiple of $M$.
We obtain a cofinal sequence with $u\in M_v(x)$ and $M(u)=q$ constant.
Pass to a subsequence on which the fractional part $\delta$ of
$\gamma(u)$ is fixed, and set $t=\gamma(u)-\delta$. Then $t\to\infty$
and
\[
                            L(u)+ct=c(q-\delta).
\]
These disagreements occupy one affine translate of the prescribed plane.
This proves the claim for $Z_x$. A constant bit for the two invariant
pieces and binary representation give the asserted reduction of $B_d$.

We now include the $E_1$ parameter. On the complement of $Y_d^*$ the
preceding reduction to $C_{d-1}$ and Theorem~\ref{low:product} send the
product into $B_d$, which we have just reduced to the desired restriction.
For $x\in Y_d^*$ the compact set $K_x$ of Lemma~\ref{low:labels} is
infinite. Otherwise $v=|K_x|!\,e_1$ fixes every limit state, and the
single binary coordinate test gives $x(u)=x(u+v)$ on some deep orthant,
contradicting freeness. Append $a_t(\lambda(T^u x))$ to $Z_x(u,t)$.
The first two bits still give all the hyperplane disagreements just
proved, and Lemma~\ref{low:labels} reads every bit of each surviving
parameter real as in Theorem~\ref{low:product}. A constant bit distinguishes
the two pieces. Binary representation completes the proof.
\end{proof}

\section{Comparison with benchmark equivalence relations}\label{alph:benchmarks}

\begin{theorem}\label{alph:jumps}
Let $E$ be the common-future relation of $d\ge2$ commuting Borel maps.
Then
\[
 E<_B E_1^{[\Z^{d-1}]},\qquad E<_B E_1^+,\qquad
 E<_B\ell_\infty,\qquad E_3\nleq_B E .
\]
\end{theorem}
\begin{proof}
A Borel injection of the underlying space into $2^\N$ codes each point
by the array of the codes of all its forward images. This reduces
$E$ to $C_d$, since equality of translates implies equality of their
values at the origin. The graph of $C_d$ is a countable union of
compact sets, one for each pair of translates. Thus $C_d\le_B
\ell_\infty$ by Rosendal's universality theorem for $K_\sigma$ relations \cite[Proposition~19]{Ros}.

For the Bernoulli jump let $D=T^{\mathbf1}$,
$\mathbf1=(1,\ldots,1)$, and put $\Gamma=\Z^d/\Z\mathbf1$. Choose
representatives $p(g)\in\N^d$ of all $g\in\Gamma$, which is possible
by diagonal padding. By \cite[Theorem~8.1]{DJK} the common futures of
$D$ admit a Borel reduction $q$ to $E_1$. Take the $\Gamma$-array
$g\mapsto q(T^{p(g)}x)$. If $T^a x=T^b y$, let $c$ be the class of
$a-b$ in $\Gamma$. For each $g$, the vectors $p(g+c)-a$ and $p(g)-b$
differ by an integral multiple of $\mathbf1$. Adding suitable
nonnegative diagonal vectors makes them equal and nonnegative.
Thus $T^{p(g+c)}x$ and $T^{p(g)}y$ have a common $D$-future.
Conversely, even one matching pair of coordinates gives a common
future for $x,y$. This proves the Bernoulli upper bound since
$\Gamma\cong\Z^{d-1}$. Enumerating these same coordinates gives the
$E_1^+$ bound. Equivalent inputs give equal sets of $E_1$-classes,
and a single shared class implies equivalence.

To prove $E_3\nleq_B C_d$, suppose that $f$ is a reduction.
On a dense $G_\delta$ subset $G$ of $P=(2^\N)^\N$ it is continuous.
Thus $E_3|G=\bigcup_i F_i$ with $F_i$ relatively closed in $G^2$.
View $P$ as a compact group and let
$H=(\bigoplus_{\N}\Z/2\Z)^\N$ have its product of discrete row
topologies. The inclusion $H\to P$ is continuous, and translation
by $H$ induces $E_3$. The pairs $(h,x)$ with $x,x+h\in G$ are
comeager in $H\times P$, since $(h,x)\mapsto(h,x+h)$ is a
homeomorphism. Baire category and Kuratowski--Ulam give an $i$ and
nonempty basic open sets $V\subset H$, $U\subset P$ such that for
comeager $h\in V$ we have $(x,x+h)\in F_i$ for comeager $x\in U$.
Since $V$ restricts just finitely many rows, its closure in $P$
contains some $b\notin H$. Choose a sequence $h_n$ of these good
$h$ tending to $b$ in $P$, using continuity of $H\to P$. For some
$x\in U$ we have $x,x+b\in G$ and $(x,x+h_n)\in F_i$ for every
$n$. Relative closedness gives $(x,x+b)\in F_i$, a contradiction.

For any countably infinite $\Gamma$, $E_3\le_B E_1^{[\Gamma]}$.
Index the input rows by $\Gamma$, interleave each row with its own
fixed binary tag from a pairwise $E_0$-inequivalent family, and
apply $E_0\le_B E_1$ to each tagged row. The tags force a matching outer translation to be zero.
The same tags force any matching pair of rows to have the same index,
so enumerating them reduces $E_3$ to $E_1^+$ as well. Both jump
bounds are therefore strict. Finally $\ell_\infty\nleq_B E_1^+$
\cite[Table~1, row~16]{WangB}, which makes the bounded-difference
upper bound strict.
\end{proof}

\begin{theorem}\label{alph:power}
Let $R$ be the triangular relation of Theorem~\ref{thm:pair}, or one
of $I_d,C_d$ for $d\ge2$, or $B_d$ for $d\ge3$. Then
$E_1<_B R$, and $R$ is incomparable with both $E_3$ and $E_1^\N$.
The conclusions also hold on the free parts of the indicated full shifts.
\end{theorem}
\begin{proof}
Write $R_\triangle$ for the triangular relation. To embed $E_1$,
take successive disjoint finite alphabets $I_n$, $|I_n|\ge2(n+1)$.
For $x=(x_j)_j\in(2^\N)^\N$ use, at position $j$ in shell $n$,
the letter of rank
\[
 2j+x_j\bigl(\nu_2(n-j+1)\bigr),\qquad 0\le j\le n ,
\]
where $\nu_2(a)$ is the exponent of $2$ in the positive integer $a$.
Distinct alphabets force matching crops to have equal total grade.
The disjoint two-letter slots force equal offsets in the second
coordinate, hence in both coordinates. In a common crop with offsets
$(u,v)$ every fixed $j\ge v$ survives in all original shells
$n\ge u+j$. As $n$ varies there, $\nu_2(n-j+1)$ takes every value,
so $x_j=y_j$ for $j\ge v$. Conversely agreement from $v$ onward
gives equal crops with offsets $(0,v)$. This continuous embedding,
together with Theorem~\ref{thm:pair}, gives $E_1<_B R_\triangle$.

We next show that every cone $[M]^\omega$ contains a compact $K$ on
which $R_\triangle$ is not hypersmooth. For finite $I$ give $[I]^s$
the undirected graph of the sliding-window edges of
Lemma~\ref{lem:products}. The chromatic number of an induced
subgraph is a submeasure of its vertex set, taking value zero on
the empty set. Its total value is arbitrarily large for fixed $s$,
by the finite Ramsey theorem for $s$-subsets of an $(s+1)$-set.
Choose successive $I_n\subseteq M$ large enough for the product
theorem of Shelah and Zapletal \cite[Theorem~1.4]{SZ}, with
$s=n+1$ in factor $n$, two colors and required submeasure greater
than one. The choices are recursive because the theorem's lower
bound on the next total submeasure depends only on previous factors.
Put $K=\prod_n[I_n]^{n+1}$, identified with its concatenations.
If $R_\triangle|K$ were hypersmooth, Lemma~\ref{lem:parity} would
give bits $h_i$ eventually recording displacement parity on its
related pairs. Apply the product theorem to the Borel coloring
$(z,i)\mapsto h_i(z)$ of $K\times\N$. A monochromatic rectangle
$\prod_n A_n\times L$ has $L$ infinite and each $A_n$ of chromatic
number greater than one. Choose one forward edge in each $A_n$.
Their concatenated endpoints $z,z'$ satisfy $U_2z=U_1z'$, so their
displacement parity is odd, contradicting $h_i(z)=h_i(z')$ on $L$.

Now suppose $f=(f_i)_i$ reduces $R_\triangle$ to $E_1^\N$. For
$a\in\N^2$ put
\[
 H_{i,a}(z)=\min\{h:\ f_i(z)(j)=f_i(U^az)(j)\text{ for all }j\ge h\}.
\]
These Borel integers exist. By Lemma~\ref{lem:reading} they are all
continuous on some $[M]^\omega$. On a compact $K$ as just constructed
choose $b_n$ bounding every $H_{i,a}|K$ for $i,|a|_1\le n$. At
index $n$ record a single injective real code for the tuple
$(f_i(z)(j))_{i\le n,\ j\ge b_n}$. If $U^az=U^bz'$ for $z,z'\in K$,
then at all sufficiently large $n$ these tuples coincide by applying
the bounds to $z,z'$ and comparing with their common future. In the
other direction, eventual equality of the tuples implies eventual
equality in each fixed row, hence $z\,R_\triangle\,z'$. This makes
$R_\triangle|K$ hypersmooth, a contradiction.

The triangular relation embeds in the free countable-alphabet plane.
Coding each letter together with its vector of additional coordinates
preserves this embedding into every higher rank over the countable or
Cantor alphabet. The proof of Theorem~\ref{thm:binary} gives the
corresponding reductions to the free binary shifts. Consequently none
of these relations reduces to $E_1^\N$. The reverse exclusions
follow from Theorem~\ref{alph:jumps} and $E_3\le_B E_1^\N$, by
coordinatewise application of $E_0\le_B E_1$.
\end{proof}

For each $R$ of Theorem~\ref{alph:power}, the strict inequalities
$R<_B R^\N$ and $R<_B R^+$ follow as well. Constant sequences give
the forward arrows. The lower bound $E_1\le_B R$ gives $E_3\le_B R^\N$
and $E_3\le_B E_1^+\le_B R^+$, excluding the reverse arrows.

\begin{theorem}\label{alph:otherbench}
Each relation $R$ of Theorem~\ref{alph:power} is incomparable with
equality of countable sets of reals $=^+$, summable symmetric
difference $E_2$, the coset relations modulo $c_0$ and $\ell_p$
for $1\le p<\infty$, and mutual absolute continuity on the Borel
probability measures on $2^\N$. It is also incomparable with the universal countable
relation $E_\infty$, the universal countable treeable relation
$E_{\infty T}$, and their countable powers.
\end{theorem}
\begin{proof}
For the coset and measure comparisons, use
$E_1\le_B R\le_B E_1^+$. By \cite[Table~1 and its parameter
rules]{WangB}, none of the indicated coset or measure relations has
$E_1$ below it, and none reduces to $E_1^+$. For $=^+$ use
$E_1\nleq_B {=^+}$ from the same table. To see $E_3\le_B{=^+}$,
enumerate all pairs $(i,z)$ with $z$ a finite modification of the
$i$th input row. Equality of these tagged ranges is exactly $E_3$.

For $E_2$ recall that $x\,E_2\,y$ means
$\sum_{j:x(j)\ne y(j)}1/(j+1)<\infty$. This relation is bireducible
with the $\ell_1$ coset relation. One arrow uses
$x\mapsto(x(j)/(j+1))_j$. For the other, encode each real coordinate
$t$ by the numbers
\[
            u_k(t)=\min\{1,\max\{0,t-k\}\},\qquad k\in\Z.
\]
For $t\ge t'$ these differences sum to $t-t'$, by subdividing
$[t',t]$ at the integers.
Reindex to get coordinates $u_i\in[0,1]$. For each $i$ take a
successive finite block of harmonic weights totaling at least one,
each weight at most $2^{-i}$. Code $u_i$ by ones on the longest
initial segment of that block of total weight at most $u_i$, and
zeros elsewhere. The harmonic weight of the symmetric difference
on block $i$ differs from $|u_i-v_i|$ by at most $2^{1-i}$. These
errors are summable, proving the asserted reduction.

For the countable benchmarks, let $G$ be the free group on two
generators acting by the Bernoulli shift on its free part $X$ with
its invariant product probability $\mu$. Suppose that $f:X\to Y$
reduces its orbit relation to the common futures of $d$ commuting
Borel maps on $Y$. For each $a\in\N^d$ each fiber of $T^a f$ is
contained in a single $G$-orbit. By Lusin--Novikov the union
$Y_0=\bigcup_a T^a f(X)$ is Borel and there is a Borel map
$s:Y_0\to X$ choosing an $s(y)$ with $T^a f(s(y))=y$ for some $a$.
Let $\lambda_{n,x}$ be the distribution of $s(T^a f(x))$ for $a$
uniform in $[0,n)^d$. It is supported on $Gx$. For fixed $x$ and
$h\in G$, choose $b,c$ with $T^b f(x)=T^c f(hx)$. Replacing the
index box at $x$ by $b+[0,n)^d$ changes the distribution by at most
$|[0,n)^d\mathbin{\triangle}(b+[0,n)^d)|/n^d$ in $\ell_1$.
The corresponding translates at $x,hx$ have the same distribution.
Thus $\|\lambda_{n,x}-\lambda_{n,hx}\|_1\to0$.

By freeness,
$p_n(g)=\int_X\lambda_{n,x}(\{g^{-1}x\})\,d\mu(x)$ defines a
probability on $G$. Invariance of $\mu$ and the preceding estimate
give $\sum_g|p_n(hg)-p_n(g)|\to0$ for every $h$, by dominated
convergence. This contradicts nonamenability of $G$ by the
$\ell_1$ criterion for amenability. The free Bernoulli orbit
relation is countable and treeable, using the two generators as its
treeing. It reduces to both universal relations and hence to their
powers. None of these four benchmarks therefore reduces to $R$.
Conversely $E_1$ reduces to none of them
\cite[Table~1, row~15]{WangB}.
\end{proof}

\section{Countable families of planar observations}
\label{sec:planar-observations}

We first record the countable-group version of the cocycle argument used
in Lemma~\ref{lem:parity}. If $F$ is hypersmooth and $c:F\to G$ is a
Borel cocycle with values in a countable abelian group, there are Borel
$p_n$ such that $p_n(x)-p_n(y)=c(x,y)$ eventually for each $xFy$.
Indeed on a smooth level with classifier $s$ consider the relation on
pairs $(x,g)$ given by $s(x)=s(y)$ and $g-h=c(x,y)$. There are only countably many classes in each
fiber of $(x,g)\mapsto s(x)$, so the Harrington--Kechris--Louveau argument
in Lemma~\ref{lem:parity} proves it smooth. Let $j$ be its classifier.
The analytic set of pairs $(s(x),j(x,g))$ has countable sections, and
Lusin's countable-sections theorem covers it by countably many Borel
graphs \cite[Exercise~35.13]{Kec}. Choose the first graph whose value
at $s(x)$ equals $j(x,g)$ for some $g$. The available values are the
same throughout each smooth class, and the chosen $g$ is unique.
It gives a Borel potential there. Apply this argument to each level.

\begin{lemma}\label{lem:planar-observations}
Let $T$ be a free Borel $\N^2$-action. Suppose there are Borel maps
$\phi_i$ into binary planar arrays satisfying
$\phi_i(T^a x)=T^a\phi_i(x)$ and
$\bigcap_i P_{\phi_i(x)}=\{0\}$ for every $x$.
Then the common-future relation $E$ of $T$ is hypersmooth.
\end{lemma}

\begin{proof}
Let $P_n(x)=\bigcap_{i\le n}P_{\phi_i(x)}$. These are invariant Borel
subgroups. Let $N$ be the first index at which their ranks attain their
minimum. Work on the countably many invariant strata fixing $N$ and
$P_N=P$. Put $\Lambda=\operatorname{span}_{\mathbb Q}(P)\cap\Z^2$,
write $q:\Z^2\to\Z^2/\Lambda$ and choose an additive section $\sigma$
of $q$. For every $n\ge N$ the rational span of $P_n$ equals that
of $P$.

The tuple $(\phi_i)_{i\le N}$ is a planar array over a finite alphabet
with period group $P$, since finitely many witnesses for a period work
after one common crop. Its common-future relation is hypersmooth by
binary representation and Schneider's planar theorem
\cite[Corollary~5.10 and Theorem~6.24]{Sch}. On this period stratum
the displacement of a pair of related tuples is well defined modulo $P$.
Apply the cocycle argument above, then pass from $\Z^2/P$ to
$\Z^2/\Lambda$ and lift by $\sigma$. This gives Borel $p_n(x)\in\Z^2$
with
\[
 p_n(x)-p_n(y)=\sigma q\Delta(x,y)
 \quad\text{eventually for each }xEy.
\]

We construct, for every integer $r\ge1$, a finite coloring separating
pairs with $T^a x=T^b y$, $a,b\in[0,r]^2$ and
$0\ne a-b\in\Lambda$. For each possible $v=a-b$ choose the first $i$
with $v\notin P_{\phi_i(x)}$. This index and the group
$P'=P_{\phi_i(x)}$ are class-invariant. The image $\bar v$ of $v$ in
$G=\Z^2/P'$ has finite order, since $v$ belongs to the rational span of
$P_{\max(i,N)}$. Write $\pi:\Z^2\to G$, $S=\pi(\N^2)$ and
$J=\langle\bar v\rangle$. For $z=\phi_i(x)$ choose the least diagonal
crop $M(z)$ after which $z$ factors through $\pi$, as in
Lemma~\ref{lem:period-rank}, giving a function $Z_x$ on $S$.
For a bounded witness as above the two values of $M$ differ by at most
$r$. In fact the quadrant above $(M(\phi_i(x))+r)\mathbf1$ on the
$y$ side translates by $a-b$ into the exact quadrant on the $x$ side
and lies above $b$. Thus the color $M\bmod(2r+1)$ separates the pair
unless their depths coincide.

Choose $t\in\N^2$ with $\pi(t)+J\subseteq S$ by lifting the finite
set $J$ and moving all lifts into $\N^2$. The domain
$S'=\pi(r\mathbf1+t)+J+S$ is $J$-invariant and $S'-\pi(b)\subseteq S$.
If the two depths coincide then $Z_y(s)=Z_x(s+\bar v)$ on $S'$,
by the witness. These restrictions are distinct, since invariance of
$Z_x|S'$ under $\bar v$ gives the period $v$ on the whole quadrant
above $(M+r)\mathbf1+t+v^-$. Translation by $\bar v$ acts on the
space of restrictions in finite cycles. A Borel three-coloring of
the cycles separates each state from its distinct successor. For
instance start each cycle at its least point in a Borel order, alternate
two colors, and use a third at the last point of an odd cycle. Multiply
this color and the depth color over the finitely many $v$ in the ball.
All group and index choices range over countably many invariant pieces,
and the palette size $m_r$ can be bounded in terms of $r$ alone.

We give the passage from these colorings to hypersmoothness. Use the
sup norm throughout. On a coset of $\Lambda$ in $\Z^2$ connect distinct
sites at distance at most $r$. Given a proper $m_r$-coloring, consider
the colors in order, retaining a site when no previously retained site
is adjacent to it. The retained sites are at mutual distance greater
than $r$, and every site lies within $r$ of one. Assign it a nearest
retained site, breaking ties in lexicographic order of the offsets.
This rule commutes with translations and uses only the labels within
$R_r=(m_r+2)r$ of the given site. Indeed each color step requires
one more neighborhood of radius $r$. In a forward quadrant label site
$u$ by the color of $T^u x$. These labels are proper on each coset,
since the upper corner of two adjacent sites gives a witness in
$[0,r]^2$ with their nonzero displacement. The rule applies on the
intersection of the coset with the quadrant. Its values at sites
with the required neighborhood agree under any translation matching
the labels on that neighborhood.

Choose integers $r_n>n+4\sum_{j<n}r_j$ for $n\ge1$. Set $p_0=0$,
$B_0=0$, and $B_n-B_{n-1}=3n+2R_{r_n}+2r_n+1$. With $u_j(x)=
\|p_j(x)-p_{j-1}(x)\|$, put
\[
 k_n(x)=\sum_{j=1}^n (u_j(x)-n)_+,\qquad
 A_n(x)=p_n(x)+(B_n+k_n(x))\mathbf1,\qquad A_0=0.
\]
Since $k_n-k_{n-1}\ge u_n-2n+1$, each coordinate of $A_n-A_{n-1}$
is at least $n+2R_{r_n}+2r_n$. For $xEy$ the two sequences of
$u_j$ agree eventually, and each fixed initial term eventually
contributes zero to $k_n$. Hence
\[
             A_n(x)-A_n(y)=\sigma q\Delta(x,y)
             \quad\text{for all sufficiently large }n .
\]
In particular the two sequences of successive increments eventually
agree.

Starting with $\xi_0=0$ and $z_0=x$, evaluate the rule of scale $r_n$
at $A_n(x)+\xi_{n-1}(x)$, in its $\Lambda$-coset in the forward chart
of $x$. Let $\xi_n$ equal $\xi_{n-1}$ plus the offset selected by the
rule, and put $z_n(x)=T^{A_n(x)+\xi_n(x)}x$. Then
$\xi_n\in\Lambda$ and $\|\xi_n\|\le\sum_{j\le n}r_j$. In making the
next selection its whole determining neighborhood is above the preceding
physical position, by the bound on $A_n-A_{n-1}$. Consequently $z_n$
is a Borel function of $z_{n-1}$ and that increment. In particular
equal states with equal subsequent increments stay equal.

Fix finitely many related points $x_j$, including $x_0$. In the
physical coordinates of $x_0$ their centers at stage $n$ lie at
\[
       A_n(x_j)+\xi_{n-1}(x_j)+\Delta(x_0,x_j).
\]
For sufficiently large $n$, their determining neighborhoods lie above
the fixed witness crops. Indeed $\min A_n\ge n+2R_{r_n}+2r_n$ and
$\|\xi_{n-1}\|\le\sum_{j<n}r_j$. The centers lie in the same
$\Lambda$-coset and are within $r_n$ of the reference center, since
their differences from it have norm at most
$2\sum_{j<n}r_j+\max_j\|\Delta(x_0,x_j)-\sigma q\Delta(x_0,x_j)\|$.
Their selected sites therefore come from one separated family in a
sup-norm ball of radius $2r_n$. There are at most $25$ such sites,
by dividing each coordinate interval into at most five intervals of
diameter at most $r_n$. For $26$ inputs, take a stage beyond agreement
of all the increment sequences. Two selected sites coincide and the
two corresponding $z_n$-sequences agree from then on.

Let $F$ be eventual equality of the sequences $z_n(x)$. It is
hypersmooth, refines $E$, and has at most $25$ classes in each
$E$-class. To recover $E$, consider in each class those $F$-classes
meeting every forward orbit from every member. At least one qualifies.
Otherwise choose one forward orbit avoiding each of the finitely many
$F$-classes, and take a common future of their starting points.
The qualifying classes have a Borel list of representatives in the
forward orbit of $x$. A point $T^b x$ represents one precisely if
for every $a$ some $T^{a+c}x$ is $F$-related to $T^b x$, because any
other forward orbit has a common future with $x$. Enumerate the
qualifying $b$ and discard repeats modulo $F$. At coordinate $k$
record the finite nonempty set of tails $(z_n(y))_{n\ge k}$ of the
representatives $y$, using an injective Borel real code for finite
sets. For related inputs these sets agree eventually, since the two
finite lists represent the same $F$-classes. A single equal set yields
$F$-related representatives and hence $E$-related inputs. This is
a reduction to $E_1$ on the stratum. Constant stratum labels give the
same conclusion on the full space.
\end{proof}

\begin{theorem}\label{thm:planar-absorption}
$C_2\times E_1\sim_B C_2$.
\end{theorem}
\begin{proof}
By Lemma~\ref{lem:free-replacement} take the first coordinate $x$ free.
Put $\phi_i(x)(u)=x(u)(i)$. Where $\bigcap_iP_{\phi_i(x)}=0$,
Lemma~\ref{lem:planar-observations} gives a reduction to $E_1$.
Its product with $E_1$ reduces to $E_1$ by pairing the reals term by
term. To reduce $E_1$ to $C_2$, send $(a_s)_s$ to the array with
Cantor letter coding $(s,a_s)$ at $(s,t)$. The index forces equal
first-coordinate crops.

On the remaining invariant set choose the first nonzero $v$ in the
intersection. Every forward state $z$ of $x$ has a least bit layer
$h(z)$ with a $v$-disagreement somewhere, by freeness. Every fixed
finite family of layers loses all such disagreements after one common
crop. Thus $h(T^u x)\to\infty$ as $\min_i u_i\to\infty$.
At $u$ code the data
\[
               \bigl(T^u x,\ h(T^u x),\
                         (a_{h(T^u x)+j})_{j\ge0}\bigr)
\]
in a Cantor letter. Equal futures with eventually equal parameters give
equal crops by this growth. An equality of letters gives a common
future and equal suffixes beginning at the same index. A constant bit
combines the two reductions. Fixing a parameter gives the converse.
\end{proof}

\subsection{A rank-one jump bound in dimension three}
\begin{theorem}\label{cmp:three-jump}
$B_3<_B E_1^{[\Z]}$.
\end{theorem}
\begin{proof}
On $Y_3$ use the linear form $\lambda(a)=a_1-a_2$ and the
embedding $\iota:\Z^2\to\Z^3$ given by $\iota(p,q)=(p,p,q)$.
Its image is $\ker\lambda$. The action of $\N^2$ generated by the
physical shifts $T^{(1,1,0)}$ and $T^{(0,0,1)}$ is free there.
Its common-future relation $F$ consists precisely of the
$R_3$-pairs of displacement in $\ker\lambda$. Indeed, if
$T^a x=T^b y$ with $a-b=\iota(v)$, use exponents $v^+,v^-$
in the planar action and pad both by $(n,n)$ until
$\iota(v^++(n,n))-a=\iota(v^-+(n,n))-b\ge0$. The reverse
inclusion is immediate.

For each $o\in\N^3$ form the binary planar observation
\[
                    z_o(x)(p,q)=x(o+(p,p,q)).
\]
These maps are equivariant for the two generators. Fix
$x\in Y_3$ and $0\ne v\in\Z^2$, and set $h=\iota(v)$.
The real plane $\ker\lambda$ contains the positive diagonal and $h$.
By the definition of $Y_3$ there is a sequence $a_n$ tending
to infinity in every coordinate, with $\lambda(a_n)$ constant and
$x(a_n+h^-)\ne x(a_n+h^+)$.
Set $o=a_0+h^-$. For all sufficiently large $n$,
$a_n-a_0=(p_n,p_n,q_n)$ with $p_n,q_n\to\infty$. Thus $z_o(x)$
takes different values at $(p_n,q_n)$ and $(p_n,q_n)+v$ arbitrarily
far inside the quadrant. In particular $v$ is not an eventual period
of $z_o(x)$. The intersection of the period groups of the countably
many $z_o(x)$ is trivial at each $x$. Lemma~\ref{lem:planar-observations}
therefore gives a Borel reduction $g$ of $F$ to $E_1$.

For $m\in\Z$ set $u(m)=(\max(m,0),\max(-m,0),0)$, so that
$\lambda(u(m))=m$. Send $x\in Y_3$ to the $\Z$-indexed sequence
$\bigl(g(T^{u(m)}x)\bigr)_{m\in\Z}$. If $T^a x=T^b y$ and
$s=\lambda(a-b)$, then $T^{u(m+s)}x$ and $T^{u(m)}y$ have a common
future of displacement $a-b-u(m+s)+u(m)\in\ker\lambda$.
Indeed, padding both physical witnesses makes the subtracted crops
nonnegative. The indicated sequences match modulo $E_1$ after the
outer translation $s$. Conversely, even one matching pair of columns
gives an $F$-pair of physical translates and hence a common future
for $x,y$. This reduces $R_3$ to $E_1^{[\Z]}$.

The decomposition $B_3\sim_B C_2\sqcup R_3$ and the general bound
$C_2\le_B E_1^{[\Z]}$ now give the asserted upper reduction. The
two summands can be distinguished by prefixing the same summand bit
to each real at every $E_1$ stage in every column. Finally
$E_3\le_B E_1^{[\Z]}$ and $E_3\not\le_B B_3$ by Theorem~\ref{alph:jumps} and its proof, so this upper bound is strict.
\end{proof}

\noindent\begin{minipage}{\textwidth}
\small
\textsc{School of Mathematical Sciences and School of Pre-university,}\\
\textsc{Dalian Minzu University}\\[0.4em]
\textit{Email address:}\enspace
\href{mailto:wangruijun@dlnu.edu.cn}{\texttt{wangruijun@dlnu.edu.cn}}
\end{minipage}
\end{document}